\documentclass[lettersize,journal]{IEEEtran}
\usepackage[T1]{fontenc}
\usepackage{amsmath,amssymb,amsfonts,bm}
\usepackage{graphicx}
\usepackage{epstopdf}
\usepackage{booktabs,multirow,adjustbox}
\usepackage{algorithm,algorithmic}
\usepackage{cite}
\usepackage{xurl}
\usepackage{textcomp}
\usepackage{xcolor}
\usepackage[colorlinks=true,linkcolor=blue,citecolor=blue,urlcolor=blue,bookmarks=false]{hyperref}
\usepackage{orcidlink}
\NewCommandCopy{\PlainCite}{\cite}
\RenewDocumentCommand{\cite}{o m}{%
  \textcolor{blue}{\IfNoValueTF{#1}{\PlainCite{#2}}{\PlainCite[#1]{#2}}}}
\NewCommandCopy{\PlainEqref}{\eqref}
\RenewDocumentCommand{\eqref}{m}{\textcolor{blue}{\PlainEqref{#1}}}

\graphicspath{{figures/}}
\begin{document}

\title{An Improved Sum-of-Exponentials Method Based on Weighted Balanced Truncation for Fractional Viscoacoustic Wave Equations}

\author{Xu~Guo, Yuhan~Liao, Feng~Wang\textsuperscript{\orcidlink{0009-0001-8343-858X}}, and Yan~Zhu%
\thanks{This research was supported by the National Key R\&D Program of China (No. 2023YFA1008903), the National Natural Science Foundation of China (No. 12671666), the Taishan Scholars Program of Shandong Province of China (tstp20250521), and the Natural Science Foundation of Shandong Province (No. ZR2024JQ008). \textit{(Corresponding author: Feng Wang.)}}%
\thanks{Xu Guo is with the Geotechnical and Structural Research Center, Shandong University, Jinan 250061, Shandong, China.}%
\thanks{Feng Wang is with the Institute of Geotechnical and Underground Engineering, Shandong University, Jinan, 250061, Shandong, China (e-mail: \textrm{wangfeng\_2022@mail.sdu.edu.cn}).}%
\thanks{Yan Zhu is with the School of Mathematics, Shandong University, Jinan, 250100, Shandong, China.}%
\thanks{Yuhan Liao is with the National Graduate School for Elite Engineers, Shandong University, Jinan 250100, Shandong, China.}}

\markboth{IEEE Transactions on Geoscience and Remote Sensing}%
{Guo et al.: WBT-SOE for Fractional Viscoacoustic Wave Equations}

\maketitle

\begin{abstract}
The anelastic properties of the Earth cause strong attenuation and dispersion of seismic waves, thereby reducing the resolution and accuracy of seismic imaging. Time-fractional wave equations based on Kjartansson's constant-Q theory are widely recognized in geophysics as a reliable model for frequency-independent Q. However, fractional derivatives are nonlocal in time, so direct discretization must store the entire wavefield history: memory grows linearly and the computational cost grows quadratically with the number of time steps. To address the numerical difficulties in solving this model, this paper proposes a fast fractional wavefield modeling method (WBT-SOE) for heterogeneous viscoacoustic media. The method approximates the fractional-derivative kernel with a finite sum of exponentials, converting the convolution over the entire wavefield history into recursive updates of a finite number of auxiliary memory variables, thereby avoiding storage of the complete wavefield history. Specifically, square-root weighted balanced truncation is first used to compress the initial exponential expansion, and damped Gauss–Newton optimization combined with greedy node deletion is further applied to reduce the number of exponential terms as much as possible. Meanwhile, to accommodate spatial variations in attenuation within heterogeneous media, the computational domain is divided into several subdomains, and an independent SOE approximation is constructed in each subdomain. Numerical results show that, while maintaining the accuracy of both kernel approximation and wavefield modeling, the proposed method substantially reduces the number of auxiliary memory variables compared with existing numerical algorithms, significantly decreasing the storage requirements for wavefield history data and the computational cost, and thus improving the simulation efficiency of seismic wave propagation in complex heterogeneous viscoacoustic media.
\end{abstract}


\section{Introduction}\label{secI}

\IEEEPARstart{T}{he} wave equations can effectively simulate wave propagation in geological media and are important tools for revealing subsurface structures and supporting geophysical exploration and deep imaging \cite{ref1,ref2}. However, under the effects of geometrical spreading of the wavefront and intrinsic absorption in the medium, seismic waves exhibit clear anelastic characteristics as they propagate through real media \cite{ref3,ref4}. Attenuation reduces seismic image resolution with increasing depth, while dispersion and transmission loss change how amplitude varies with offset \cite{ref5}. Developing forward modeling methods that accurately describe anelastic effects is therefore important for improving the resolution and accuracy of seismic imaging \cite{ref6,ref7}.

In time-domain seismic attenuation modeling, attenuation is usually described by a series of relaxation mechanisms \cite{ref8,ref9}. The basic idea is to decompose the viscoelastic response of the medium into several dissipative processes with different relaxation times and represent them using combinations of mechanical elements such as springs and dashpots. Common rheological models include the standard linear solid, the generalized Maxwell body (GMB), and the generalized Zener body (GZB) \cite{ref10,ref11}. A single relaxation mechanism has only one relaxation time and produces an absorption peak of limited width on the frequency axis, making it difficult to describe constant-$Q$ behavior over a wide frequency band. Combining mechanisms with different relaxation times allows their absorption peaks to overlap and approximate constant $Q$ over a finite band \cite{ref3}. The parameters of these models correspond to specific dissipative mechanisms and have clear physical meanings. Each relaxation mechanism also corresponds to an auxiliary memory variable in the time domain that can be updated recursively, facilitating implementation in time-domain finite differences \cite{ref12,ref13}. In practice, the viscoacoustic or viscoelastic modulus is often approximated by a low-order rational function, or the continuous relaxation spectrum is replaced by a discrete spectrum, so that the broadband constant-$Q$ response is represented as a superposition of finitely many first-order relaxation processes \cite{ref14,ref15,ref16}. However, the overall accuracy still requires further evaluation, particularly when waves propagate across several wavelengths \cite{ref17}. In addition, $Q$ is usually represented implicitly by a set of parameters obtained through linear or nonlinear optimization \cite{ref10,ref11,ref17}. Interactions between the parameters can also complicate nonlinear inversion for $Q$ \cite{ref18,ref19}.

Power-law attenuation, by comparison, belongs to a class of fractional viscoelastic models. It describes constant-$Q$ behavior in a relatively simple form and agrees with experimental observations that attenuation is approximately linear in frequency over many bands, meaning that $Q$ is approximately constant \cite{ref4,ref20,ref21}. These models have therefore attracted broad interest in geophysics. The time-fractional viscoacoustic wave equations \cite{ref21,ref22,ref23,ref24} based on Kjartansson's constant-$Q$ theory \cite{ref4} are determined by two parameters, the phase velocity at a reference frequency and the quality factor $Q$ \cite{ref23}. They therefore offer a simpler parameterization over a wider frequency range. Forward modeling and inversion with the time-fractional wave equations remain challenging because the complete time history must be stored \cite{ref22,ref24,ref25}. In real media, losses caused by scattering and absorption are usually relatively small, and the attenuation of seismic energy can be viewed as a small perturbation to propagation \cite{ref3,ref4}. For example, $Q$ usually ranges from 10 to 200, and the corresponding fractional exponent $ 2\gamma=\beta=(2/\pi)\arctan(1/Q)$ is approximately $10^{-3}$ to $10^{-1}$ \cite{ref3}. Because the Abel kernel is flat, classical finite-difference methods that directly describe the time-fractional stress--strain relation face large memory requirements. Carcione et al.~\cite{ref22} and Zhu~\cite{ref24} used the Gr\"unwald--Letnikov approximation to simulate viscoacoustic and anisotropic viscoelastic wavefields, respectively. This approximation requires storing the truncated history of wavefield variables at each time step. To reduce storage requirements, MacDonald et al.~\cite{ref25} proposed an adaptive time-step memory strategy that improves efficiency by reducing the number of past wavefields used in the convolution, although the achievable memory saving is limited. Lu and Hanyga~\cite{ref26} transformed the fractional time derivative into an integral over an infinite interval and discretized it using Laguerre quadrature. Replacing the full wavefield history with roughly thirty quadrature variables substantially reduced storage. This idea is consistent with the Yuan--Agrawal framework \cite{ref27,ref28}, which introduces auxiliary functions to transform the fractional time derivative into an integral over a semi-infinite domain. The integral is usually evaluated using Laguerre--Gauss quadrature nodes \cite{ref29,ref30}. Because the quadrature weights decay rapidly, only the most important nodes can be retained in practice, further reducing the number of memory variables. Reducing the number of nodes, however, causes accuracy to decline noticeably over time \cite{ref29,ref31}. Xiong and Guo~\cite{ref32} analyzed the error of short-memory operator splitting, and Wang et al.~\cite{ref33} used a scaling transformation to redistribute quadrature nodes and limit the growth of projection error over time. The scaling factor has a substantial effect on accuracy and usually needs to be adjusted for the problem at hand.

SOE approximation offers another way to compute fractional derivatives. It approximates the power-law kernel with a finite linear combination of decaying exponential functions. Each exponential term corresponds to a recursively updated memory variable, allowing the long-range history integral to be evaluated with a small number of auxiliary variables. Many studies have developed efficient SOE approximations \cite{ref34,ref35,ref36,ref37}. For example, Beylkin and Monz\'on~\cite{ref34,ref35} proposed constructing SOE approximations with an improved Prony method. They first use uniform sampling to produce an oversampled, high-accuracy expansion and then compress redundant exponential modes to recover a set of decay rates and weights for a prescribed error tolerance. Jiang et al.~\cite{ref36} applied this idea to the fast computation of the Caputo fractional derivative. They separate the local singular term from the history term and update the latter recursively, avoiding storage of the complete history. Bremer et al.~\cite{ref37} used generalized Gaussian quadrature to optimize SOE nodes and weights, providing a means of compressing nodes for small fractional exponents. Zhao et al.~\cite{ref38} applied SOE approximation to the fractional constitutive relation in three-dimensional transient electromagnetic forward modeling with induced polarization, reducing history storage while maintaining accuracy. Existing SOE schemes still require substantial computation. For example, even after optimization, Prony-based constructions \cite{ref34,ref35} require about 17–21 terms for a kernel approximation accuracy of $10^{-3}$. The resulting memory and computation costs remain difficult to accommodate in large-scale, long-duration wavefield simulations.

To address these problems, this paper proposes a weighted balanced truncation sum-of-exponentials (WBT-SOE) method for fast viscoacoustic forward modeling in complex heterogeneous attenuating media. First, positivity constraints are imposed when generating the SOE. The relaxation rates must be positive and the weights nonnegative, so that each exponential term represents a physically realizable decay mode. This ensures that the combined relaxation function decays monotonically, that dissipation is nonnegative, and that negative rates do not destabilize the memory-variable recursion. Square-root weighted balanced truncation \cite{ref39,ref40} then compresses the initial expansion. Damped Gauss--Newton optimization \cite{ref41} and greedy node deletion further adjust the coefficients and remove redundant terms, reducing the number of exponential terms as far as possible under the prescribed error tolerance. To accommodate complex heterogeneous attenuating media, domain decomposition \cite{ref33} is combined with SOE approximation. The computational domain is divided into subdomains, and an improved SOE approximation is constructed in each subdomain so that the fractional derivative kernel approximation adapts to the local attenuation characteristics. To verify the proposed method, forward modeling tests are performed in typical attenuating models and complex heterogeneous attenuating media, and the results are compared with Prony-based SOE scheme \cite{ref36} and the Laguerre–Gauss short-memory algorithm (ESMA) \cite{ref33}. The numerical results show that the method accurately captures attenuation-induced amplitude and phase changes. For broadband viscoacoustic responses, the approximation error can be controlled within the prescribed tolerance. At the same kernel approximation tolerance, the gas chimney and 2D overthrust results show that the method uses fewer memory variables and takes less computation time than Prony-SOE.

\section{Methodology}\label{secII}

This section first introduces the basic theory of the constant-Q viscoacoustic wave equations. The computational bottleneck of these equations mainly arises from the Caputo fractional derivative in the constitutive relation: the fractional derivative makes the stress--strain relation nonlocal in time, usually in the form of a convolution, so that after numerical discretization the history memory terms must be stored and updated, which significantly increases the computational cost. Then, for this fractional constitutive relation, the basic idea of the sum-of-exponentials (SOE) approximation and the corresponding recursive scheme for the memory variables are introduced. Finally, the weighted balanced truncation--nonlinear-optimization sum-of-exponentials (WBT-SOE) algorithm proposed in this paper is introduced. The algorithm first uses weighted balanced truncation (WBT) to reduce the order of a high-accuracy initial SOE, and then, through nonlinear optimization, removes exponential terms one by one while satisfying the prescribed accuracy, so that the numerical computation of the fractional constitutive relation is realized with as few memory variables as possible, reducing the memory usage and computational time of viscoacoustic wavefield simulation. On this basis, the complete time-stepping scheme for solving the viscoacoustic wave equations with the obtained exponential-sum decay rates and weights is given. The above contents are introduced in turn below.

\subsection{Constant-$Q$ Viscoacoustic Wave Equations}\label{secIIA}

The propagation of constant-$Q$ viscoacoustic waves is jointly described by the momentum conservation equation, the geometric equation, and the constitutive equation, where the momentum conservation equation is

\begin{equation}\label{eq1}
\rho (x)\frac{{\partial }^{2}{u}_{i}}{\partial {t}^{2}}=\sum_{j=1}^{3} \frac{\partial {\sigma }_{ij}}{\partial {x}_{j}}+{f}_{i},i,j=1,2,3,x\in {\mathbb{R}}^{3}.
\end{equation}
In the above equation, $x=({x}_{1},{x}_{2},{x}_{3})$ denotes the spatial coordinates, $t$ the time, ${u}_{i}$ the displacement components, ${\sigma }_{ij}$ the stress tensor components, $\rho$ the density, and ${f}_{i}$ the body-force source term.

The geometric equation is as follows:

\begin{equation}\label{eq2}
{\varepsilon }_{ij}=\frac{1}{2}\left( \frac{\partial {u}_{j}}{\partial {x}_{i}}+\frac{\partial {u}_{i}}{\partial {x}_{j}} \right),i,j=1,2,3.
\end{equation}
In the above equation, ${\varepsilon }_{ij}$ denotes the strain tensor components; the last set of equations is the constitutive equation.

In a linear viscoelastic medium, the stress at a given moment depends not only on the current strain but also on the entire preceding strain history, and can be expressed as the time convolution of the relaxation function with the strain rate \cite{ref22,ref24,ref42}:

\begin{equation}\label{eq3}
{\sigma }_{ij}(x,t)=\sum_{k,l=1}^{3} \int_{0}^{t} {\psi }_{ijkl}(x,t-\tau )\frac{\partial {\varepsilon }_{kl}(x,\tau )}{\partial \tau }d\tau ,i,j=1,2,3,
\end{equation}
\noindent where ${\psi }_{ijkl}$ is the relaxation function and $\tau$ is the integration variable (history time). According to Kjartansson's constant-$Q$ theory \cite{ref4}, the relaxation function takes a power-law form; in this case, for isotropic media, the volumetric and shear responses can be written as Caputo fractional derivatives \cite{ref22,ref42}:

\begin{equation}\label{eq4}
{\sigma }_{ij}=\frac{{M}_{P}}{{\omega }_{0}^{{\beta }_{P}}}{}_{C}^{}{{D}_{t}^{{\beta }_{P}}}[\theta {\delta }_{ij}]+\frac{2{M}_{S}}{{\omega }_{0}^{{\beta }_{S}}}{}_{C}^{}{{D}_{t}^{{\beta }_{S}}}[{\varepsilon }_{ij}-\theta {\delta }_{ij}],
\end{equation}
\noindent where $\theta =\sum_{k} {\varepsilon }_{kk}$ is the volumetric strain, ${\delta }_{ij}$ is the Kronecker delta, ${\omega }_{0}$ is the reference angular frequency, ${}_{C}{D}_{t}^{\beta }$ denotes the Caputo fractional derivative of order $\beta$, and ${M}_{P}$ and ${M}_{S}$ are the P-wave modulus and the shear modulus, respectively. The fractional orders are determined by the quality factors \cite{ref4,ref22},

\begin{equation}\label{eq5}
{\beta }_{P}=\frac{2}{\pi }\arctan ({Q}_{P}^{-1}),{\beta }_{S}=\frac{2}{\pi }\arctan ({Q}_{S}^{-1}),
\end{equation}
\noindent where ${Q}_{P}$ and ${Q}_{S}$ are the quality factors of P and S waves, respectively. The corresponding moduli are

\begin{equation}\label{eq6}
{M}_{P}=\rho {c}_{P}^{2}{\cos }^{2}(\frac{\pi {\beta }_{P}}{4}),{M}_{S}=\rho {c}_{S}^{2}{\cos }^{2}(\frac{\pi {\beta }_{S}}{4}),
\end{equation}
\noindent where ${c}_{P}$ and ${c}_{S}$ are the P- and S-wave velocities at the reference frequency, respectively \cite{ref22,ref42}. For $0<\beta <1$, the Caputo fractional derivative is defined as \cite{ref42}

\begin{equation}\label{eq7}
{}_{C}^{}{{D}_{t}^{\beta }}\varepsilon =\frac{1}{\Gamma (1-\beta )}\int_{0}^{t} (t-\tau {)}^{-\beta }\frac{\partial \varepsilon }{\partial \tau }d\tau ,
\end{equation}
\noindent where $\Gamma (\cdot )$ is the Gamma function and ${\left( t-\tau \right)}^{-\beta }$ is the power-law kernel function. When ${c}_{P}={c}_{S}$ and ${Q}_{P}={Q}_{S}$, Eqs.~\eqref{eq1}--\eqref{eq4} reduce to the viscoacoustic wave equations

\begin{equation}\label{eq8}
\rho \frac{{\partial }^{2}u}{\partial {t}^{2}}=\nabla \cdot (\rho {C}_{P}{}_{C}^{}{{D}_{t}^{\beta }}\nabla u)+f,
\end{equation}
\noindent where $u$ is the scalar displacement, $f$ is the source term, $\beta =(2/\pi )\arctan ({Q}^{-1})$, and the coefficient ${C}_{P}$ is

\begin{equation}\label{eq9}
{C}_{P}={c}_{P}^{2}{\cos }^{2}(\frac{\pi \beta }{4}){\omega }_{0}^{-\beta }.
\end{equation}
Introducing the particle velocity $v=({v}_{x},{v}_{z})=\partial u/\partial t$ and the scalar stress $\sigma$, the two-dimensional velocity--stress system is

\begin{equation}\label{eq10}
\begin{aligned}
\frac{\partial {v}_{x}}{\partial t}=\frac{1}{\rho }\frac{\partial \sigma }{\partial x},\quad \frac{\partial {v}_{z}}{\partial t}=\frac{1}{\rho }\frac{\partial \sigma }{\partial z},\\
\sigma =\rho {C}_{P}{}_{C}^{}{{D}_{t}^{\beta }}\varepsilon ,\quad \frac{\partial \varepsilon }{\partial t}=\frac{\partial {v}_{x}}{\partial x}+\frac{\partial {v}_{z}}{\partial z},
\end{aligned}
\end{equation}
\noindent where $\varepsilon$ is the volumetric strain.

As can be seen from Eq.~\eqref{eq7}, the computational bottleneck of the viscoacoustic wave equations mainly arises from the fractional stress--strain relation. This relation is nonlocal in time and is essentially a history convolution: the stress at the current moment requires a weighted integration of the strain rates at all previous moments. If it is discretized and solved directly, the entire history wavefield must be stored, and the memory and computational cost will keep growing with the number of time steps. In real media, $Q$ is usually $10$--$200$ \cite{ref22,ref42}, and the fractional order $\beta$ is only about ${10}^{-3}$--${10}^{-1}$, so the kernel function ${t}^{-\beta }$ decays extremely slowly \cite{ref24,ref42}; therefore, the contribution of early strain rates to the current stress remains non-negligible for a long time, the history memory must be retained for a long time, and it is difficult to compress it effectively by simple truncation. In numerical experiments on three-dimensional orthorhombic viscoelastic media, Zhu \cite{ref24} used a 120$\times$120$\times$120 grid and retained 500 layers of history wavefields, and storing the history wavefields alone required about 90~GB. This memory cost greatly increases the difficulty of solving the equation numerically and limits the direct application of the fractional viscoacoustic wave equations. Therefore, how to efficiently approximate this fractional convolution and compress the history memory is the key to reducing the cost of viscoacoustic wavefield simulation. In addition, in real geological models $Q$ varies spatially within the computational domain, and different regions correspond to different fractional orders; it is necessary to develop corresponding numerical algorithms for this spatially variable-order feature, so as to accurately and efficiently simulate viscoacoustic wave propagation in real geological models. For the first problem, this paper adopts an improved sum-of-exponentials algorithm to approximate the fractional stress--strain relation, converting the fractional convolution into the recursive update of a small number of memory variables, thereby reducing the memory requirement and computational time of viscoacoustic wavefield simulation while satisfying the accuracy. For spatially variable $Q$, following the approach of Wang et al. \cite{ref33}, the computational domain is decomposed: according to the values of $Q$, the computational domain is divided into several subdomains, within each of which $\beta$ is constant; SOE coefficients are constructed separately in each subdomain \cite{ref42}, and the corresponding number of memory variables is allocated only to the grid points belonging to that subdomain, thereby achieving efficient simulation of heterogeneous viscoacoustic media.

\subsection{Sum-of-Exponentials Approximation of the Fractional Operator}\label{secIIB}

Let the simulation interval be $\left[ 0,T \right]$ and the time step be $\Delta t$. The kernel function ${t}^{-\beta }$ in Eq.~\eqref{eq7} is singular at $t=0$, but it is smooth on the history interval $\left[ \Delta t,T \right]$, where the lag time is no less than one time step, and can be approximated by a linear combination of a finite number of decaying exponential functions \cite{ref36,ref42}:

\begin{equation}\label{eq11}
{t}^{-\beta }\approx \sum_{j=1}^{{N}_{\exp }} {w}_{j}{e}^{-{s}_{j}t},t\in [\Delta t,T],
\end{equation}
\noindent where ${s}_{j}>0$ are the decay rates, ${w}_{j}>0$ are the weights, and ${N}_{\exp }$ is the number of exponential terms. The approximation accuracy is measured by the relative error:

\begin{equation}\label{eq12}
\max_{t\in [\Delta t,T]} \left| \,{t}^{\beta }\sum_{j=1}^{{N}_{\exp }} {w}_{j}{e}^{-{s}_{j}t}-1 \right|\leq \varepsilon ,
\end{equation}
\noindent where $\varepsilon$ is the prescribed relative tolerance. To make the coefficient construction independent of physical units, let $x=t/T$ and $\delta =\Delta t/T$; dimensionless coefficients are first constructed on $\left[ \delta ,1 \right]$ and then restored to physical units:

\begin{equation}\label{eq13}
{s}_{j}^{\mathrm{phys}}={s}_{j}/T,{w}_{j}^{\mathrm{phys}}={w}_{j}{T}^{-\beta },
\end{equation}
\noindent where ${s}_{j}^{\mathrm{phys}}$ and ${w}_{j}^{\mathrm{phys}}$ are the decay rates and weights in physical units.

Since Eq.~\eqref{eq11} holds only for $t\geq \Delta t$, Eq.~\eqref{eq7} is split into a local term within the most recent time step and an earlier history term \cite{ref36}. Assuming that the strain rate is constant within each time step, at the $n$th time step ${t}_{n}=n\Delta t$ we have

\begin{equation}\label{eq14}
\begin{gathered}{}_{C}{D}_{t}^{\beta }\varepsilon ({t}_{n})=\frac{\Delta {t}^{-\beta }}{\Gamma (2-\beta )}(\varepsilon ({t}_{n})-\varepsilon ({t}_{n-1})) \\ +\frac{1}{\Gamma (1-\beta )}\int_{0}^{{t}_{n-1}} ({t}_{n}-\tau {)}^{-\beta }\,{\varepsilon }^{'}(\tau )\,d\tau ,\end{gathered}
\end{equation}
\noindent where ${\varepsilon }^{'}(\tau )=\partial \varepsilon /\partial \tau$ is the strain rate. The first term is integrated exactly with the original singular kernel; in the second term, the lag times ${t}_{n}-\tau$ are all no less than $\Delta t$, so the kernel function can be replaced by the SOE \cite{ref36,ref42}.

After substituting Eq.~\eqref{eq11} into the history integral, each exponential term corresponds to a memory variable

\begin{equation}\label{eq15}
{\Phi }_{j}(t)=\int_{0}^{t} {e}^{-{s}_{j}(t-\tau )}{\varepsilon }^{'}(\tau )d\tau .
\end{equation}
${\Phi }_{j}$ can be understood as an exponentially weighted accumulation of the strain-rate history: the earlier the strain rate, the smaller its contribution, and the rate of decay is determined by the characteristic relaxation time ${\tau }_{j}=1/{s}_{j}$. A memory variable with large ${s}_{j}$ only ``remembers'' the most recent strain changes, whereas a memory variable with small ${s}_{j}$ retains a longer history. ${w}_{j}>0$ and ${s}_{j}>0$ ensure that each exponential term corresponds to a dissipative (relaxation) mechanism, so the constructed discrete constitutive relation satisfies the energy dissipation condition.

Differentiating both sides of Eq.~\eqref{eq15} with respect to time $t$ yields the first-order ordinary differential equation satisfied by the memory variable, that is, its time-update expression:

\begin{equation}\label{eq16}
{\Phi }_{j}^{'}(t)=-{s}_{j}{\Phi }_{j}(t)+{\varepsilon }^{'}(t),{\Phi }_{j}(0)=0.
\end{equation}
If the SOE is applied to the entire convolution, then \cite{ref42}

\begin{equation}\label{eq17}
\sigma \approx \frac{\rho {C}_{P}}{\Gamma (1-\beta )}\sum_{j=1}^{{N}_{\exp }} {w}_{j}{\Phi }_{j}.
\end{equation}
When the strain rate takes the constant value ${\varepsilon }_{n}^{'}$ on $({t}_{n-1},{t}_{n}]$, integrating Eq.~\eqref{eq16} exactly over one time step gives

\begin{equation}\label{eq18}
{\Phi }_{j}({t}_{n})={e}^{-{s}_{j}\Delta t}{\Phi }_{j}({t}_{n-1})+\frac{1-{e}^{-{s}_{j}\Delta t}}{{s}_{j}}{\varepsilon }_{n}^{'}.
\end{equation}
Since $0<{e}^{-{s}_{j}\Delta t}<1$, Eq.~\eqref{eq18} is stable for any ${s}_{j}>0$, and exponential terms with very large decay rates do not impose an additional restriction on the time step.

Combined with Eq.~\eqref{eq14}, in actual computation the SOE acts only on the history part with lags no less than $\Delta t$. The history memory variable is defined as

\begin{equation}\label{eq19}
{H}_{j}^{\left( n \right)}=\int_{0}^{{t}_{n-1}} {e}^{-{s}_{j}({t}_{n}-\tau )}{\varepsilon }^{'}(\tau )d\tau ,
\end{equation}
\noindent where the superscript $n$ denotes the time-step index. It satisfies the recurrence relation

\begin{equation}\label{eq20}
{H}_{j}^{n}={e}^{-{s}_{j}\Delta t}{H}_{j}^{n-1}+{e}^{-{s}_{j}\Delta t}\,\frac{1-{e}^{-{s}_{j}\Delta t}}{{s}_{j}\Delta t}(\varepsilon ({t}_{n-1})-\varepsilon ({t}_{n-2})).
\end{equation}
The discrete constitutive relation is

\begin{equation}\label{eq21}
\begin{aligned}
\sigma ({t}_{n})&\approx \rho {C}_{P}\Bigl[ \frac{\Delta {t}^{-\beta }}{\Gamma (2-\beta )}(\varepsilon ({t}_{n})-\varepsilon ({t}_{n-1}))\\
&\quad+\frac{1}{\Gamma (1-\beta )}\sum_{j=1}^{{N}_{\exp }} {w}_{j}{H}_{j}^{\left( n \right)} \Bigr].
\end{aligned}
\end{equation}
Thus, each grid point only needs to store ${N}_{\exp }$ memory variables rather than the entire strain history; the computational cost of the constitutive update per step is reduced from $\mathcal{O}(n)$ to $\mathcal{O}({N}_{\exp })$, and the total time-stepping cost is $\mathcal{O}({N}_{t}{N}_{\exp })$. For the complete viscoelastic system of Eq.~\eqref{eq4}, the bulk branch and the shear branch use the SOEs corresponding to ${\beta }_{P}$ and ${\beta }_{S}$, respectively; in the two-dimensional case each grid point needs to store ${N}_{P}+3{N}_{S}$ memory variables, where ${N}_{P}$ and ${N}_{S}$ are the numbers of exponential terms of the SOEs corresponding to volumetric and shear deformation, respectively. It can thus be seen that both the memory requirement and the computational cost are proportional to the number of exponential terms, and reducing ${N}_{\exp }$ at a given accuracy is the key to improving computational efficiency.

The construction of an SOE usually starts from an integral representation of the power function: the infinite integral is first discretized numerically, and the resulting large number of exponential terms is then compressed. Beylkin and Monz{\'{o}}n \cite{ref34,ref35} and Jiang et al. \cite{ref36} gave efficient SOEs of fractional kernels based on Prony-type methods, and Guo et al. \cite{ref42} further reduced the number of exponential terms at extremely small orders starting from a new integral representation. However, these methods usually still require more than ten memory variables; for three-dimensional viscoelastic problems, every additional exponential term requires storing one more wavefield for each grid point and each strain component, so the memory cost remains large. In addition, Prony-type compression is controlled by the tolerance of its internal Hankel matrix rather than directly targeting the relative error of Eq.~\eqref{eq12}, and the resulting number of terms is often larger than actually needed. To alleviate this problem, this paper proposes the weighted balanced truncation--nonlinear-optimization sum-of-exponentials (WBT-SOE) algorithm, which aims to compress the memory variables as much as possible while satisfying the prescribed accuracy, thereby greatly improving the computational efficiency of the fractional viscoacoustic wave equations.

\subsection{Weighted Balanced Truncation with Nonlinear-Optimization Sum of Exponentials (WBT-SOE) Algorithm}\label{secIIC}

The WBT-SOE algorithm compresses the exponential terms in two steps. In the first step, weighted balanced truncation is used to perform linear order reduction on a high-accuracy initial SOE with many terms, compressing hundreds of terms to within a few tens; in the second step, with the WBT result as the initial value, redundant exponentials are deleted one by one through positivity-constrained nonlinear optimization, and after each deletion the decay rates and weights of the remaining terms are readjusted, until deleting one more term can no longer satisfy the accuracy requirement.

\subsubsection{Weighted Balanced Truncation Order Reduction}

First, a high-accuracy initial sum-of-exponentials approximation of the power-law kernel ${t}^{-\beta }$ is constructed. Letting $s={u}^{1/\beta }$, the power function can be written in the following integral form \cite{ref42}:

\begin{equation}\label{eq22}
{t}^{-\beta }=\frac{1}{\Gamma \left( 1+\beta \right)}\int_{0}^{\infty } \exp \left( -t\,{u}^{1/\beta } \right)du,
\end{equation}
\noindent where $u$ is the integration variable. Compared with the classical representation, Eq.~\eqref{eq22} contains no nearly singular weight function near the origin, and $\Gamma (1+\beta )\to 1$ ($\beta \to 0$), so it is numerically more stable when the fractional order is very small. The integral is truncated at a finite upper limit, and its truncation error is computed exactly through the incomplete Gamma function; on subintervals partitioned in geometric proportion, adaptive Gauss--Legendre quadrature is used for numerical integration. Each quadrature node ${u}_{k}$ and its weight ${q}_{k}$ correspond to an exponential term ${s}_{k}={u}_{k}^{1/\beta }$, ${w}_{k}={q}_{k}/\Gamma (1+\beta )$; since the quadrature weights are always positive, the decay rates and weights of the resulting initial SOE are all positive. The initial SOE is highly accurate, but its number of terms usually reaches several hundred, with a large amount of redundancy, so it needs to be further optimized to eliminate the redundant terms and improve computational efficiency.

WBT was proposed by Lin et al. \cite{ref40}; its idea is to regard SOE compression as a model order reduction problem of a linear dynamical system. Applying the Laplace transform to the initial SOE with $N$ terms gives a sum-of-poles form, which can be written as the transfer function of a stable linear system \cite{ref40}:

\begin{equation}\label{eq23}
\sum\limits_{j=1}^{N} \frac{{w}_{j}}{z+{s}_{j}}=c(zI-A{)}^{-1}b,
\end{equation}
\noindent where $z$ is the Laplace transform variable, $I$ is the identity matrix of order $N$, and $A$, $b$, and $c$ are the state matrix, input vector, and output vector of the system, respectively:

\begin{equation}\label{eq24}
A=-\operatorname{diag}({s}_{1},\ldots ,{s}_{N}),{b}_{j}=\sqrt{{w}_{j}},c={b}^{T},
\end{equation}
\noindent where ${b}_{j}$ is the $j$th component of $b$. Thus, the optimization of the exponential terms is transformed into reducing the system order while preserving the input--output characteristics of the system. Classical balanced truncation \cite{ref39} balances the controllability and observability of the system over the entire time axis, whereas the fractional kernel only needs to be approximated on the finite interval $\left[ \delta ,1 \right]$. Since this kernel function varies sharply in the short-time range (near $\delta$) and decays slowly in the long-time range (near 1), in order to account for both time scales simultaneously and avoid the numerical difficulties caused by the singularity, the kernel function is first shifted by $a=\eta \delta$, that is, $a$ is taken as the new time origin, where $\eta \in [0,1]$ is the shift coefficient. This paper takes $\eta =0.9$, a value that follows the setting of the inverse-power kernel example in the public code of Lin et al. \cite{ref40}; numerical tests show that this value places the shifted origin close to the left endpoint $\delta$ of the interval without crossing it, achieving a good balance between computational cost and accuracy. The shifted weights and input vector are:

\begin{equation}\label{eq25}
{\tilde{w}}_{j}={w}_{j}{e}^{-a{s}_{j}},{\tilde{b}}_{j}=\sqrt{{\tilde{w}}_{j}},
\end{equation}
\noindent where ${\tilde{w}}_{j}$ and ${\tilde{b}}_{j}$ are the shifted weights and input vector components, respectively.

WBT introduces a weight function $\rho (v)$ on the finite time horizon $\ell=(1-a)/2$ to modify the Gramian matrices \cite{ref40,ref43}. Here $v\in [0,\ell]$ is the time-lag variable; $\ell=(1-a)/2$ is taken because the Hankel operator corresponding to the shifted kernel acts on ${v}_{1}+{v}_{2}$ (${v}_{1},{v}_{2}\in [0,\ell]$), whose values exactly cover the shifted target interval $\left[ a,1 \right]$. The weight function $\rho (v)>0$ is used to adjust the relative importance of different lag times in the order reduction. Gramian matrices are matrices in control theory that characterize the controllability and observability of a system: the controllability Gramian $P$ reflects the degree to which the input excites each state, and the observability Gramian $Q$ reflects the degree to which each state contributes to the output. Since the weights of the initial SOE are all positive, the system is symmetric ($A={A}^{T}$, $c={b}^{T}$), and the two are equal:

\begin{equation}\label{eq26}
{P}_{ij}={Q}_{ij}={\tilde{b}}_{i}{\tilde{b}}_{j}\int_{0}^{\ell} {e}^{-({s}_{i}+{s}_{j})v}\rho (v{)}^{2}\,dv,
\end{equation}
\noindent where ${P}_{ij}$ and ${Q}_{ij}$ are the $\left( i,j \right)$th elements of $P$ and $Q$, respectively (note that $Q$ is a Gramian matrix, different from the quality factor $Q$). When $\rho \equiv 1$, WBT reduces to time-limited balanced truncation \cite{ref43,ref44}. For the power-law kernel, we take

\begin{equation}\label{eq27}
\rho (v)=(v+\delta {)}^{-1/2}.
\end{equation}
This weight function increases the weight of the short-lag segment, so that the order-reduction error is distributed more uniformly over the entire interval \cite{ref40}.

Following the steps of Lin et al. \cite{ref40}, Cholesky decompositions $\boldsymbol{P}=\boldsymbol{S}{\boldsymbol{S}}^{*}$ and $\boldsymbol{Q}=\boldsymbol{L}{\boldsymbol{L}}^{*}$ are performed on $\boldsymbol{P}$ and $\boldsymbol{Q}$ ($\boldsymbol{S}$ and $\boldsymbol{L}$ are lower triangular matrices, and the superscript $*$ denotes the conjugate transpose), and the singular value decomposition ${\boldsymbol{S}}^{*}\boldsymbol{L}=\boldsymbol{U\Sigma }{\boldsymbol{V}}^{*}$ is computed, where $\boldsymbol{U}$ and $\boldsymbol{V}$ are orthogonal matrices and $\boldsymbol{\Sigma }$ is the diagonal matrix composed of the singular values. The magnitudes of the singular values reflect the contributions of the modes to the kernel function. Since $\boldsymbol{P}=\boldsymbol{Q}$ in this paper, the balancing transformation reduces to the orthogonal eigenvectors of $\boldsymbol{P}$; when the number of initial terms reaches several hundred, $\boldsymbol{P}$ is severely ill-conditioned, so in actual computation $\boldsymbol{P}$ is not formed explicitly; instead, Eq.~\eqref{eq26} is discretized by positive-weight Gauss quadrature to construct a square-root factor $\boldsymbol{F}$ satisfying $\boldsymbol{P}\approx {\boldsymbol{F}}^{T}\boldsymbol{F}$, and the singular value decomposition is applied directly to $\boldsymbol{F}$ to avoid squaring the condition number. The first $r$ dominant modes are retained ($r$ is the reduced order), the reduced system matrix is diagonalized as $\boldsymbol{\Lambda }$, and the reduced decay rates and weights are obtained:

\begin{equation}\label{eq28}
{\hat{w}}_{j}={\hat{b}}_{j}{\hat{c}}_{j},{\hat{s}}_{j}=-{\Lambda }_{jj},j=1,\ldots ,r,
\end{equation}
\noindent where ${\Lambda }_{jj}$ is the $j$th diagonal element of the diagonal matrix $\boldsymbol{\Lambda }$, and ${\hat{b}}_{j}$ and ${\hat{c}}_{j}$ are the $j$th components of the diagonalized input vector and output vector, respectively. Finally, the shift is reversed: ${\hat{w}}_{j}\leftarrow {\hat{w}}_{j}{e}^{a{\hat{s}}_{j}}$. The symmetric positive-definite projection ensures that ${\hat{s}}_{j}$ lies within the range of the original decay rates, and the weights are squared amplitudes, so the reduced SOE still satisfies ${\hat{s}}_{j}>0$ and ${\hat{w}}_{j}\geq 0$.

The singular values in WBT measure the error in a weighted operator norm, which is not consistent with the relative error defined by Eq.~\eqref{eq12}. Therefore, this paper does not adopt a truncation criterion based on the tail sum of singular values; instead, the error of Eq.~\eqref{eq12} is checked one by one for different orders r from small to large, and the smallest order satisfying the accuracy requirement is taken as the output of WBT and used as the initial value of the subsequent nonlinear optimization.

\subsubsection{Positivity-Constrained Nonlinear Optimization}

WBT is a linear projection method; its result is close to optimal in the sense of the weighted norm, but in the sense of the relative maximum error of Eq.~\eqref{eq12} there is generally still redundancy. To this end, this paper draws on the nonlinear optimization idea of Bremer et al. \cite{ref37} to further delete terms one by one from the SOE obtained by WBT: each time one exponential term is deleted, and then the damped Gauss--Newton method is used to simultaneously adjust the decay rates and weights of the remaining terms so that they compensate for the contribution of the deleted term. Unlike the original method, this paper directly takes the relative error of the kernel function as the optimization objective and keeps the decay rates and weights positive throughout the optimization.

On $\left[ \delta ,1 \right]$, m logarithmically uniformly distributed training points ${\left\{ {x}_{i} \right\}}_{i=1}^{m}$ are taken, and for an SOE with $n$ terms the relative residual is defined as

\begin{equation}\label{eq29}
{R}_{i}={x}_{i}^{\beta }\sum_{j=1}^{n} {w}_{j}{e}^{-{s}_{j}{x}_{i}}-1,i=1,\ldots ,m,
\end{equation}
\noindent where ${R}_{i}$ is the relative residual at the $i$th training point. To avoid negative decay rates or negative weights during the optimization, logarithmic parameters are introduced:

\begin{equation}\label{eq30}
{p}_{j}=\log {w}_{j},{q}_{j}=\log {s}_{j}.
\end{equation}
No matter how the parameters are updated, ${w}_{j}={e}^{{p}_{j}}>0$ and ${s}_{j}={e}^{{q}_{j}}>0$ always hold. Denoting by ${C}_{ij}={x}_{i}^{\beta }{w}_{j}{e}^{-{s}_{j}{x}_{i}}$ the relative contribution of the $j$th term at ${x}_{i}$, the analytical Jacobian matrix is

\begin{equation}\label{eq31}
\frac{\partial {R}_{i}}{\partial {p}_{j}}={C}_{ij},\frac{\partial {R}_{i}}{\partial {q}_{j}}=-{x}_{i}{s}_{j}{C}_{ij}.
\end{equation}
Denote the parameter vector to be optimized by $\xi=({p}_{1},\ldots ,{p}_{n},{q}_{1},\ldots ,{q}_{n}{)}^{T}$, the residual vector by $R=({R}_{1},\ldots ,{R}_{m}{)}^{T}$, and by $J$ the $m\times 2n$ Jacobian matrix composed of Eq.~\eqref{eq31}. At each iteration, the augmented least-squares problem

\begin{equation}\label{eq32}
\min_{\Delta \xi} {\left\| \left[ \begin{gathered}J(\xi) \\ \sqrt{\lambda }\,I\end{gathered} \right]\Delta \xi+\left[ \begin{gathered}R(z) \\ \mathbf{0}\end{gathered} \right] \right\|}_{2}
\end{equation}
\noindent is solved, where $\Delta \xi$ is the parameter increment, $I$ is the identity matrix of order $2n$, and $\lambda >0$ is the damping parameter: if the residual sum of squares decreases, the step is accepted and $\lambda$ is decreased; otherwise $\lambda$ is increased and the problem is solved again. Eq.~\eqref{eq32} is solved by QR decomposition without explicitly forming ${J}^{T}J$; at the same time, the step size is limited to avoid excessively large multiplicative changes of the parameters along flat directions.

After the $k$th term is deleted, the residual changes from $R$ to $R-{C}_{\cdot k}$ (${C}_{\cdot k}$ is the column vector composed of ${C}_{ik}$), which needs to be compensated by the remaining $2n-2$ parameters. Removing both the weight column and the decay-rate column of the $k$th term from $J$ gives ${J}_{k}$, and the importance of this term is measured by the residual error after linearized compensation \cite{ref37}:

\begin{equation}\label{eq33}
{\mu }_{k}=\min_{d} {\left\| {J}_{k}d-\left( {C}_{\cdot k}-R \right) \right\|}_{2},
\end{equation}
\noindent where $d$ is the linearized compensation increment of the remaining parameters and ${\mu}_{k}$ is the importance indicator of the $k$th term. The smaller ${\mu }_{k}$ is, the more easily the remaining terms can compensate after the $k$th term is deleted, so it is deleted first. In actual computation, a very small regularization term is added to this least-squares problem to ensure stability.

Candidate terms are tried for deletion in order of increasing ${\mu }_{k}$. Each time a term is deleted, Eq.~\eqref{eq32} is solved with the remaining terms as the initial value, and the error of Eq.~\eqref{eq12} is then computed on a logarithmic--linear test grid independent of the training points, while the extreme points of the relative error curve are also searched to avoid missing narrow error peaks between training points. The deletion is accepted only when the error does not exceed the tolerance; otherwise, the state before the deletion is restored and the next candidate is tried. Each time a deletion is accepted, ${\mu }_{k}$ of each term is recomputed and the next round begins; the procedure stops when none of the candidates can be deleted. Throughout the process the decay rates and weights always remain positive, and the SOE accepted at each step satisfies the accuracy requirement.

\subsubsection{Algorithm Workflow}

The error budget of each stage is allocated from tight to loose: $0.04\varepsilon$ for the initial quadrature, $0.65\varepsilon$ for the WBT order reduction, and $0.85\varepsilon$ for the deletion by nonlinear optimization, leaving a margin for the subsequent unit conversion and final check. Finally, the physical units are restored according to Eq.~\eqref{eq13}, Eq.~\eqref{eq12} is checked on a denser independent grid, and coefficients whose error exceeds $\varepsilon$ are not adopted. The complete workflow is summarized as Algorithm~\ref{alg1}.

\begin{algorithm}[!t]
\caption{WBT-SOE}
\label{alg1}
\begin{algorithmic}
\REQUIRE fractional order $\beta$, time step $\Delta t$, simulation duration $T$, relative tolerance $\varepsilon$.
\STATE 1. Let $\delta =\Delta t/T$, and generate a high-accuracy initial SOE by the adaptive positive-weight quadrature of Eq.~\eqref{eq22}.
\STATE 2. Perform weighted balanced truncation according to Eqs.~\eqref{eq23}--\eqref{eq28}, and select the minimum reduced order $r$ using Eq.~\eqref{eq12}.
\STATE 3. With the WBT result as the initial value, delete terms one by one and refit according to Eqs.~\eqref{eq29}--\eqref{eq33}; only deletions that pass the independent check are accepted.
\STATE 4. Restore the physical units according to Eq.~\eqref{eq13} and perform the final check; the resulting SOE is used in Algorithm~\ref{alg2} for wavefield time stepping.
\ENSURE positive decay rates and weights ${\left\{ {s}_{j},{w}_{j} \right\}}_{j=1}^{{N}_{\exp }}$.
\end{algorithmic}
\end{algorithm}

The SOE coefficients depend only on $\beta$, $\Delta t$, $T$, and $\varepsilon$, and can be generated offline once before the wavefield simulation. For the viscoelastic system of Eq.~\eqref{eq4}, Algorithm~\ref{alg1} is called with ${\beta }_{P}$ and ${\beta }_{S}$ for the bulk branch and the shear branch, respectively; for media with spatially variable $Q$, following the domain decomposition of Section~\ref{secIIA}, Algorithm~\ref{alg1} is called separately for the $Q$ value of each subdomain. Compared with generating the coefficients, the computational cost of wavefield time stepping is much larger, so the cost of offline generation is negligible. The time-stepping scheme for solving the viscoacoustic wave equations with this set of coefficients is given below.

\subsection{Viscoacoustic Wavefield Time Stepping Based on the Sum-of-Exponentials Approximation}\label{secIID}

Algorithm~\ref{alg1} outputs a set of positive decay rates and weights ${\left\{ {s}_{j},{w}_{j} \right\}}_{j=1}^{{N}_{\exp }}$ of the power-law kernel ${t}^{-\beta }$, which only gives the way to approximate the fractional convolution; it still needs to be embedded into the time stepping of the wave equations to obtain the wavefield. Following the short-memory scheme of Guo et al. \cite{ref42}, this section gives the complete discretization procedure for solving the velocity--stress system of Eq.~\eqref{eq10} with this set of coefficients.

First, the time-independent coefficients are precomputed. For media with spatially variable $Q$, following the domain decomposition of Section~\ref{secIIA}, the quality factor of the subdomain containing grid point $x$ is $Q(x)$; $\beta (x)$ is obtained from Eq.~\eqref{eq5}, and the decay rates ${s}_{j}(x)$, weights ${w}_{j}(x)$, and number of terms ${N}_{\exp }(x)$ of this subdomain are then obtained from Algorithm~\ref{alg1}. At each grid point, the decay factor and input factor of the memory variables are computed as

\begin{equation}\label{eq34}
{a}_{j}={e}^{-{s}_{j}\Delta t},{b}_{j}=\frac{1-{e}^{-{s}_{j}\Delta t}}{{s}_{j}},j=1,\ldots ,{N}_{\exp },
\end{equation}
\noindent together with the relaxed modulus and the local-term coefficient \cite{ref42}

\begin{equation}\label{eq35}
{E}_{R}=\frac{\rho {C}_{P}}{\Gamma (1-\beta )},\kappa =\frac{\Delta {t}^{1-\beta }}{1-\beta },
\end{equation}
\noindent where ${a}_{j}$ and ${b}_{j}$ are the decay factor and input factor of the memory variables in Eq.~\eqref{eq18}, and the dependence on $x$ is omitted for brevity. Guo et al. \cite{ref42} pointed out that when a decay rate is very close to zero, ${e}^{-{s}_{j}\Delta t}\approx 1$ and $(1-{e}^{-{s}_{j}\Delta t})/{s}_{j}\approx \Delta t$ should be taken to avoid numerical instability; this paper directly computes ${b}_{j}=-\mathrm{expm}1(-{s}_{j}\Delta t)/{s}_{j}$ with the expm1 function, which avoids the loss of significant digits caused by subtracting two close numbers and naturally covers this case. The above coefficients need to be computed only once before time stepping.

The time discretization uses a staggered grid: the velocities ${v}_{x}$ and ${v}_{z}$ are defined at the half-integer time levels ${t}_{n-1/2}$, and the stress $\sigma$ and memory variables ${\Phi }_{j}$ are defined at the integer time levels ${t}_{n}$. From the last equation of Eq.~\eqref{eq10}, the increment of the volumetric strain within $({t}_{n-1},{t}_{n}]$ is expressed by the velocity divergence at the midpoint of this time step:

\begin{equation}\label{eq36}
\varepsilon ({t}_{n})-\varepsilon ({t}_{n-1})=\Delta t{r}^{n-1/2},{r}^{n-1/2}=\frac{\partial {v}_{x}^{n-1/2}}{\partial x}+\frac{\partial {v}_{z}^{n-1/2}}{\partial z},
\end{equation}
\noindent that is, a constant strain rate ${\varepsilon }_{n}^{'}={r}^{n-1/2}$ is taken within each time step, consistent with the assumption of Eq.~\eqref{eq14}. Denoting ${\Phi }_{j}^{n}={\Phi }_{j}({t}_{n})$ and comparing Eq.~\eqref{eq15} with Eq.~\eqref{eq19} gives ${H}_{j}^{\left( n \right)}={a}_{j}{\Phi }_{j}^{n-1}$, so the discrete constitutive relation \eqref{eq21} and the memory-variable recursion \eqref{eq18} can be written in a form containing only the current strain rate and the memory variables of the previous time level:

\begin{equation}\label{eq37}
{\sigma }^{n}={E}_{R}[\kappa {r}^{n-1/2}+\sum_{j=1}^{{N}_{\exp }} {w}_{j}{a}_{j}{\Phi }_{j}^{n-1}],
\end{equation}
\begin{equation}\label{eq38}
{\Phi }_{j}^{n}={a}_{j}{\Phi }_{j}^{n-1}+{b}_{j}{r}^{n-1/2},j=1,\ldots ,{N}_{\exp }.
\end{equation}
The velocity is advanced by the momentum equation:

\begin{equation}\label{eq39}
{v}_{x}^{n+1/2}={v}_{x}^{n-1/2}+\frac{\Delta t}{\rho }\frac{\partial {\sigma }^{n}}{\partial x},{v}_{z}^{n+1/2}={v}_{z}^{n-1/2}+\frac{\Delta t}{\rho }\frac{\partial {\sigma }^{n}}{\partial z}.
\end{equation}
The first term in Eq.~\eqref{eq37} is the exact integral of the singular kernel within the most recent time step, and the second term gives, through ${N}_{\exp }$ memory variables, the history contribution with lags no less than $\Delta t$; Eq.~\eqref{eq38} is the exact integral of Eq.~\eqref{eq16} over one time step and is unconditionally stable for any ${s}_{j}>0$, so the time step is constrained only by the CFL condition of the elastic wave part. Guo et al. \cite{ref42} advanced the velocity and stress with a second-order exponential Strang splitting: first a half-step update of the velocity, then a full-step update of the memory variables and stress, and finally another half-step update of the velocity; merging the two velocity half steps of adjacent time steps yields the staggered leapfrog scheme of Eq.~\eqref{eq39}, and the two advance the velocity in the same way. Since computing ${\sigma }^{n}$ requires ${\Phi }_{j}^{n-1}$ of the previous level, in actual computation the stress is first updated by Eq.~\eqref{eq37} and the memory variables are then overwritten in place by Eq.~\eqref{eq38}, so only one level of memory variables needs to be stored during the entire time stepping. Any stable spatial discretization can be used for the spatial derivatives, and within the absorbing layer it suffices to multiply ${v}_{x}$, ${v}_{z}$, $\sigma$, and ${\Phi }_{j}$ by the corresponding damping attenuation factors.

For the complete viscoelastic system of Eq.~\eqref{eq4}, the treatment is the same \cite{ref42}. Let the SOEs of the bulk branch and the shear branch be ${\left\{ {s}_{l}^{\left( P \right)},{w}_{l}^{\left( P \right)} \right\}}_{l=1}^{{N}_{P}}$ and ${\left\{ {s}_{l}^{\left( S \right)},{w}_{l}^{\left( S \right)} \right\}}_{l=1}^{{N}_{S}}$, obtained by calling Algorithm~\ref{alg1} with ${\beta }_{P}$ and ${\beta }_{S}$, respectively; the corresponding ${a}_{l}^{\left( P \right)}$, ${b}_{l}^{\left( P \right)}$, ${\kappa }_{P}$ and ${a}_{l}^{\left( S \right)}$, ${b}_{l}^{\left( S \right)}$, ${\kappa }_{S}$ are computed by Eqs.~\eqref{eq34} and \eqref{eq35}. In the two-dimensional case, denote the volumetric strain rate by ${r}_{\theta }=\partial {v}_{x}/\partial x+\partial {v}_{z}/\partial z$ and denote ${r}_{ij}=\frac{1}{2}(\partial {v}_{i}/\partial {x}_{j}+\partial {v}_{j}/\partial {x}_{i})-{r}_{\theta }{\delta }_{ij}$, $(i,j)\in \{(x,x),(z,z),(x,z)\}$; ${N}_{P}$ memory variables ${\Phi }_{\theta ,l}$ are defined for ${r}_{\theta }$, and ${N}_{S}$ memory variables ${\Phi }_{ij,l}$ are defined for each ${r}_{ij}$, all of which are updated by Eq.~\eqref{eq38} with the coefficients of their respective branches. The stress update is

\begin{equation}\label{eq40}
\begin{aligned}
{\sigma }_{ij}^{n}&={E}_{P}[{\kappa }_{P}{r}_{\theta }^{n-1/2}+\sum_{l=1}^{{N}_{P}} {w}_{l}^{\left( P \right)}{a}_{l}^{\left( P \right)}{\Phi }_{\theta ,l}^{n-1}]{\delta }_{ij}\\
&\quad+2{E}_{S}[{\kappa }_{S}{r}_{ij}^{n-1/2}+\sum_{l=1}^{{N}_{S}} {w}_{l}^{\left( S \right)}{a}_{l}^{\left( S \right)}{\Phi }_{ij,l}^{n-1}],
\end{aligned}
\end{equation}
\noindent where ${E}_{P}={M}_{P}{\omega }_{0}^{-{\beta }_{P}}/\Gamma (1-{\beta }_{P})$ and ${E}_{S}={M}_{S}{\omega }_{0}^{-{\beta }_{S}}/\Gamma (1-{\beta }_{S})$. The velocity is advanced by the momentum equation \eqref{eq1} in the same staggered leapfrog manner. In this case each grid point needs to store ${N}_{P}+3{N}_{S}$ memory variables, consistent with the analysis in Section~\ref{secIIB}. The complete time-stepping workflow is summarized as Algorithm~\ref{alg2}.

\begin{algorithm}[!t]
\caption{Viscoacoustic Wavefield Time Stepping Based on the WBT-SOE Sum of Exponentials}
\label{alg2}
\begin{algorithmic}
\REQUIRE model parameters $\rho (x)$, ${c}_{P}(x)$, $Q(x)$, reference angular frequency ${\omega }_{0}$, time step $\Delta t$, simulation duration $T$, relative tolerance $\varepsilon$, source $f$.
\STATE 1. Offline precomputation: perform domain decomposition of the computational domain according to $Q(x)$; for each subdomain, obtain $\beta$ from Eq.~\eqref{eq5}, call Algorithm~\ref{alg1} to obtain ${\left\{ {s}_{j},{w}_{j} \right\}}_{j=1}^{{N}_{\exp }}$, and then compute ${C}_{P}$, ${a}_{j}$, ${b}_{j}$, ${E}_{R}$, and $\kappa$ according to Eqs.~\eqref{eq9}, \eqref{eq34}, and \eqref{eq35}.
\STATE 2. Initialization: ${v}_{x}^{1/2}={v}_{z}^{1/2}=0$, ${\sigma }^{0}=0$, ${\Phi }_{j}^{0}=0$.
\STATE 3. For $n=1,2,\ldots ,{N}_{t}$ (${N}_{t}=T/\Delta t$), execute in turn:
\STATE \hspace{1.5em}(a) compute the strain rate ${r}^{n-1/2}$ from ${v}_{x}^{n-1/2}$ and ${v}_{z}^{n-1/2}$ according to Eq.~\eqref{eq36};
\STATE \hspace{1.5em}(b) compute the stress ${\sigma }^{n}$ from ${r}^{n-1/2}$ and ${\Phi }_{j}^{n-1}$ according to Eq.~\eqref{eq37};
\STATE \hspace{1.5em}(c) update the memory variables ${\Phi }_{j}^{n}$ according to Eq.~\eqref{eq38}, overwriting ${\Phi }_{j}^{n-1}$ in place;
\STATE \hspace{1.5em}(d) add $f({t}_{n})$ at the source point in the form of a stress increment, and apply damping attenuation to ${\sigma }^{n}$ and ${\Phi }_{j}^{n}$ within the absorbing layer;
\STATE \hspace{1.5em}(e) compute ${v}_{x}^{n+1/2}$ and ${v}_{z}^{n+1/2}$ according to Eq.~\eqref{eq39}, and apply damping attenuation within the absorbing layer.
\ENSURE wavefield snapshots at each time and receiver records.
\end{algorithmic}
\end{algorithm}

In Algorithm~\ref{alg2}, the constitutive update at each grid point and each step involves only the recursion of ${N}_{\exp }$ memory variables, and both memory and computational cost are proportional to ${N}_{\exp }$ and independent of the number of time steps already advanced. Therefore, each exponential term reduced by Algorithm~\ref{alg1} at a given accuracy means that in Algorithm~\ref{alg2} each grid point stores one fewer memory variable and performs one fewer recursive update per step, which can effectively improve the efficiency of viscoacoustic wavefield simulation. For the complete viscoelastic system, it suffices to replace (b) and (c) in Step 3 with Eq.~\eqref{eq40} and the update of the corresponding memory variables.

\section{Numerical Examples}\label{secIII}

In this section, the accuracy and efficiency of WBT-SOE are examined with four types of two-dimensional models: a homogeneous medium, a two-layer $Q$ medium, a gas chimney, and an overthrust model. The first two numerical cases are used to examine the attenuation characteristics, the convergence with respect to the number of memory variables, and the ability to handle interfaces with abrupt $Q$ changes; the latter two numerical cases contain multiple quality factors and strong lateral heterogeneity and are used to examine the applicability of the method in complex media. The comparison objects are two representative short-memory schemes: the Prony-compression-based sum-of-exponentials method of Jiang et al. \cite{ref36} (Prony-SOE), and the efficient short-memory algorithm based on generalized Laguerre--Gauss quadrature of Wang et al. \cite{ref33} (ESMA). To reflect only the differences in the memory-term approximation itself, all spatial discretization methods share the same scheme: the velocity--stress viscoacoustic wave equations of Eq.~\eqref{eq10} are solved and advanced according to Algorithm~\ref{alg2}; the spatial derivatives are computed with staggered-grid finite differences, and the time discretization uses the staggered leapfrog scheme ($\Delta t=1$~ms); except that the top boundaries of the gas chimney and overthrust models are free surfaces, quadratic damping absorbing layers 20 grid points thick are set around the computational domain. The source is a Ricker wavelet with a dominant frequency of 15~Hz; the reference frequency is ${f}_{0}=100$~Hz (${\omega }_{0}=2\pi {f}_{0}$), and the density is taken as the constant $\rho=2200$~kg/m$^3$. For spatially variable quality factors, the domain decomposition strategy is adopted, and the sum-of-exponentials coefficients are generated separately for each $Q$ value. The numbers of terms of WBT-SOE and Prony-SOE are determined automatically by the kernel-function tolerance $\varepsilon$, with $\varepsilon ={10}^{-2},{10}^{-3},\ldots ,{10}^{-7}$; the accuracy of ESMA is controlled by the number of Laguerre--Gauss quadrature nodes, with ${ N}_{\exp }=4,8,12,16,20,24$, and the scaling factor is selected according to the empirical formula of \cite{ref33} as a function of the simulation duration. None of the above models has an analytical solution; therefore, following \cite{ref42}, the Prony-SOE numerical solution with $\varepsilon ={10}^{-8}$ under the same discretization scheme is taken as the reference solution. The ${L}_{2}$ error of this solution relative to the direct-convolution solution that stores all time levels is less than $3\times {10}^{-7}$, more than two orders of magnitude lower than the errors of the methods under test, so it can serve as the benchmark for accuracy evaluation.

To quantitatively evaluate the accuracy of each method, let $\sigma$ and ${\sigma }_{\mathrm{ref}}$ denote the stress wavefields of the method under test and the reference solution at time $t$, respectively, and let ${\Omega }_{h}$ be the set of interior grid points excluding the absorbing layers. The relative ${L}_{2}$ error and the relative maximum error of the wavefield are defined as:

\begin{equation}\label{eq41}
{E}_{2}(t)=\frac{{\left( \sum_{x\in {\Omega }_{h}} |\sigma (x,t)-{\sigma }_{\mathrm{ref}}(x,t){|}^{2} \right)}^{1/2}}{{\left( \sum_{x\in {\Omega }_{h}} |{\sigma }_{\mathrm{ref}}(x,t){|}^{2} \right)}^{1/2}},
\end{equation}
\begin{equation}\label{eq42}
{E}_{\infty }(t)=\frac{\max_{x\in {\Omega }_{h}} |\sigma (x,t)-{\sigma }_{\mathrm{ref}}(x,t)|}{\max_{x\in {\Omega }_{h}} |{\sigma }_{\mathrm{ref}}(x,t)|}.
\end{equation}
For surface records, let $d$ and ${d}_{\mathrm{ref}}$ denote the stress records at all receivers and all time samples, respectively; their relative ${L}_{2}$ error is defined as:

\begin{equation}\label{eq43}
{E}_{\mathrm{rec}}=\frac{{\left\| d-{d}_{\mathrm{ref}} \right\|}_{2}}{{\left\| {d}_{\mathrm{ref}} \right\|}_{2}}.
\end{equation}
\subsection{Two-Dimensional Homogeneous Model}\label{secIIIA}

\begin{figure*}[!t]
\centering
\includegraphics[width=\textwidth]{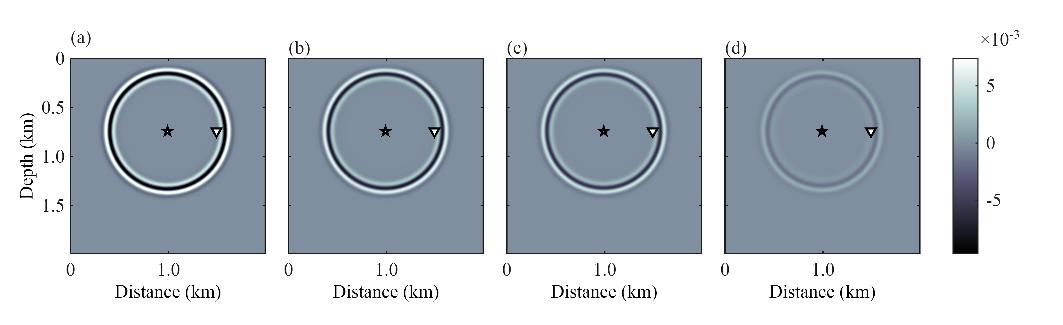}
\caption{Stress snapshots of the two-dimensional homogeneous medium at $t=0.4$~s, computed by WBT-SOE ($\varepsilon ={10}^{-4}$). (a) Elastic medium; (b) $Q=50$; (c) $Q=32$; (d) $Q=10$. The pentagram denotes the source, and the inverted triangle denotes the receiver ${\mathrm{R}}_{1}$.}
\label{fig1}
\end{figure*}

\begin{figure}[!t]
\centering
\includegraphics[width=\columnwidth]{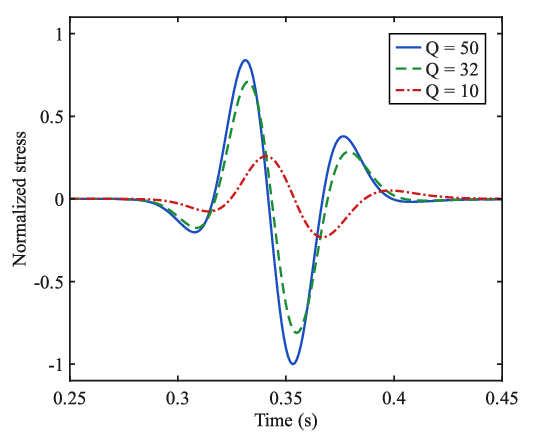}
\caption{Stress records at receiver ${R}_{1}$ in the homogeneous medium. The curves are computed by WBT-SOE ($\varepsilon ={10}^{-4}$) and correspond to Q=50, 32, and 10, respectively.}
\label{fig2}
\end{figure}

The computational domain of the two-dimensional homogeneous model is 2~km $\times$ 2~km, the number of grid points is $200\times 200$, $\Delta x=\Delta z=10$~m, the P-wave velocity at the reference frequency is ${c}_{P}=1800$~m/s, the quality factors are taken as $Q=10$, 32, and 50, and a non-attenuating acoustic medium (hereafter referred to as the elastic medium) is used as the comparison. The source is located at ($x$, $z$) = (1.0, 0.75)~km, the receiver ${R}_{1}$ is located at (1.5, 0.75)~km, and the simulation duration is $T=0.5$~s. Fig.~\ref{fig1} shows the wavefield snapshots at $t=0.4$~s. Compared with the elastic medium, the seismic waves in the viscoacoustic media show obvious amplitude attenuation and delay; the smaller $Q$ is, the more obvious these differences are. Fig.~\ref{fig2} further shows the stress records at ${R}_{1}$ computed by WBT-SOE ($\varepsilon ={10}^{-4}$). Taking $Q=50$ as the baseline, the peak amplitudes for $Q=32$ and $Q=10$ decrease to about 81\% and 26\%, respectively; relative to the elastic medium, the traveltime delays for $Q=50$, 32, and 10 are about 2.8, 4.4, and 15.0~ms, respectively. The amplitude attenuation comes from the dissipation of high-frequency components by the absorption of the viscoacoustic medium; the traveltime delay reflects the velocity dispersion of the constant-$Q$ model: the dominant frequency of the source (15~Hz) is much lower than the reference frequency (100~Hz), so the phase velocity is lower than the reference velocity, and the smaller $Q$ is, the larger the difference between the two. If forward modeling ignores the attenuation and dispersion of the medium, the resulting records will carry both amplitude errors and traveltime errors, affecting amplitude- or traveltime-based imaging and inversion. The above characteristics are consistent with the constant-$Q$ theory \cite{ref4} and the results of \cite{ref33}, indicating that WBT-SOE correctly reproduces the amplitude attenuation and velocity dispersion in viscoacoustic media.

\begin{figure*}[!t]
\centering
\includegraphics[width=0.98\textwidth]{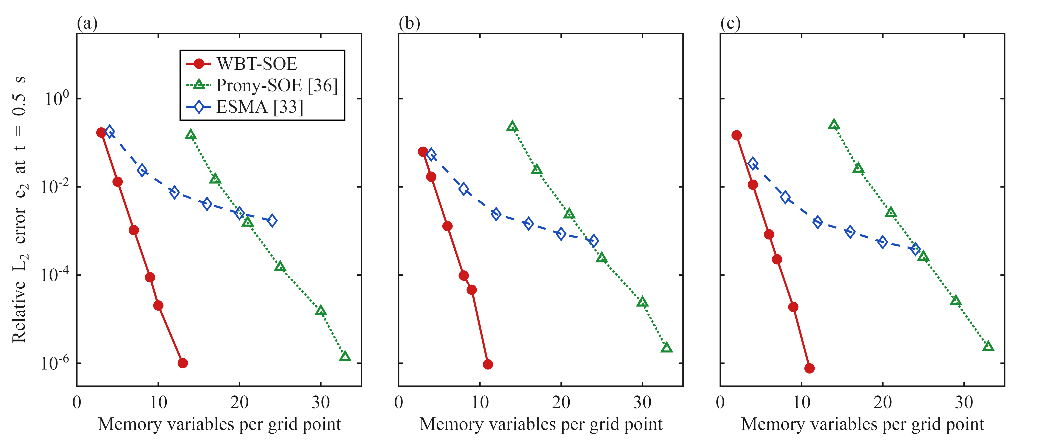}
\caption{Variation of the relative ${L}_{2}$ wavefield error ${E}_{2}$ of the homogeneous medium at $t=0.5$~s with the number of memory variables per grid point. (a) $Q=10$; (b) $Q=32$; (c) $Q=50$. From left to right, the sum-of-exponentials methods correspond to $\varepsilon {=10}^{-2},\ldots {,10}^{-7}$, and ESMA corresponds to 4, 8, 12, 16, 20, and 24 nodes.}
\label{fig3}
\end{figure*}

Fig.~\ref{fig3} shows the variation of the final-time wavefield error ${E}_{2}$ with the number of memory variables per grid point. For both sum-of-exponentials-based methods, the error decreases approximately exponentially as the number of memory variables increases, indicating that the wavefield accuracy can be controlled by the single parameter $\varepsilon$. At the same error level, WBT-SOE always requires the fewest memory variables. ESMA converges more slowly: taking $Q=10$ as an example, when the number of nodes increases to 24, its error ${E}_{2}=1.71\times {10}^{-3}$ is still higher than that of WBT-SOE using only 7 terms (${E}_{2}=1.05\times {10}^{-3}$). Table~\ref{tabI} summarizes the computational cost of each method for $Q=10$. Under $\varepsilon ={10}^{-4}$, the wavefield errors of WBT-SOE and Prony-SOE are of the same order of magnitude (${E}_{2}$ is $1.05\times {10}^{-3}$ and $1.52\times {10}^{-3}$, respectively), while the computational time of WBT-SOE is reduced from 7.41~s to 1.39~s (a reduction of 81.2\%).

\begin{table*}[!t]
\centering
\caption{Computational time and wavefield error at $t=0.5$~s for the homogeneous medium ($Q=10$)}
\label{tabI}
\small
\setlength{\tabcolsep}{5pt}
\renewcommand{\arraystretch}{1.15}
\begin{adjustbox}{max width=\linewidth}
\begin{tabular}{cccccc}
\toprule
Method & $\varepsilon$ & ${N}_{\exp }$ & Computational time (s) & ${E}_{2}$ & ${E}_{\infty }$ \\
\midrule
ESMA & --- & 8 & 2.78 & $0.0240$ & $0.0204$ \\
ESMA & --- & 16 & 6.11 & $4.13\times { 10}^{-3}$ & $4.33\times { 10}^{-3}$ \\
ESMA & --- & 24 & 9.84 & $1.71\times { 10}^{-3}$ & $1.93\times { 10}^{-3}$ \\
Prony-SOE & ${10}^{-3}$ & 17 & 5.05 & $0.0145$ & $0.0163$ \\
Prony-SOE & ${10}^{-4}$ & 21 & 7.41 & $1.52\times { 10}^{-3}$ & $1.72\times { 10}^{-3}$ \\
Prony-SOE & ${10}^{-6}$ & 30 & 9.73 & $1.50\times { 10}^{-5}$ & $1.69\times { 10}^{-5}$ \\
WBT-SOE & ${10}^{-3}$ & 5 & 1.04 & $0.0131$ & $0.0137$ \\
WBT-SOE & ${10}^{-4}$ & 7 & 1.39 & $1.05\times { 10}^{-3}$ & $1.04\times { 10}^{-3}$ \\
WBT-SOE & ${10}^{-6}$ & 10 & 2.07 & $2.05\times { 10}^{-5}$ & $1.96\times { 10}^{-5}$ \\
\bottomrule
\end{tabular}
\end{adjustbox}
\end{table*}

Table~\ref{tabII} shows the variation of the required number of terms with $T$ for $\Delta t=1$~ms and $\varepsilon ={10}^{-4}$. The numbers of terms of both sum-of-exponentials methods increase slowly with $T$: taking $Q=10$ as an example, the number of terms of WBT-SOE increases from 7 to 12, while that of Prony-SOE increases from 21 to 31. As $T$ increases from 0.5~s to 200~s (a factor of 400), the number of terms required by WBT-SOE is always 33\%--39\% of that of Prony-SOE, and the difference between the two increases from 14 to 19 terms. This indicates that the longer the simulation time, the more memory variables WBT-SOE saves at each grid point.

\begin{table}[!t]
\centering
\caption{Number of exponential terms required to approximate ${t}^{-\beta }$ for different simulation durations ($\Delta t=1$~ms, $\varepsilon ={10}^{-4}$)}
\label{tabII}
\small
\setlength{\tabcolsep}{5pt}
\renewcommand{\arraystretch}{1.15}
\begin{adjustbox}{max width=\linewidth}
\begin{tabular}{cccccc}
\toprule
\multirow{2}{*}{$T$ (s)} & \multirow{2}{*}{${N}_{t}$} & \multicolumn{2}{c}{$Q=10$} & \multicolumn{2}{c}{$Q=50$} \\
\cmidrule(lr){3-4}\cmidrule(lr){5-6}
 & & WBT-SOE & Prony-SOE & WBT-SOE & Prony-SOE \\
\midrule
0.5 & 500 & 7 & 21 & 6 & 21 \\
1 & 1000 & 8 & 23 & 6 & 22 \\
2 & 2000 & 8 & 24 & 7 & 24 \\
5 & 5000 & 9 & 25 & 7 & 25 \\
10 & 10000 & 9 & 26 & 8 & 26 \\
20 & 20000 & 10 & 27 & 8 & 27 \\
50 & 50000 & 11 & 29 & 9 & 29 \\
100 & ${10}^{5}$ & 11 & 30 & 9 & 30 \\
200 & $2\times {10}^{5}$ & 12 & 31 & 10 & 31 \\
\bottomrule
\end{tabular}
\end{adjustbox}
\end{table}

Table~\ref{tabIII} shows the variation of the wavefield error and computational cost with the time step for $T=10$~s and $\varepsilon ={10}^{-4}$; the errors in the table are relative differences from the results of the adjacent smaller time step. At $\Delta t=1$~ms, tightening $\varepsilon$ from ${10}^{-4}$ to ${10}^{-6}$ causes a wavefield difference of $5.72\times {10}^{-4}$, which is of the same order of magnitude as the difference between 0.5~ms and 0.25~ms ($1.02\times {10}^{-3}$). Therefore, for $\Delta t\geq 0.5$~ms the overall accuracy is mainly determined by the temporal discretization error, and when the time step is further reduced, $\varepsilon$ needs to be tightened simultaneously. When the number of time steps increases from 5000 to 80000, the number of exponential terms of WBT-SOE increases only from 9 to 11, which is always about 35\%--38\% of that of Prony-SOE (25--30 terms) at the same tolerance; the time per step remains stable at 4.55--5.20~ms, and the computational time increases from 25.23~s to 415.87~s, approximately linearly with the number of time steps. This indicates that the time step can be chosen flexibly according to the accuracy requirement without significantly increasing the storage of memory variables.

\begin{table*}[!t]
\centering
\caption{Effect of the time step in the $T=10$~s simulation of the homogeneous medium ($Q=10$) ($\varepsilon ={10}^{-4}$)}
\label{tabIII}
\small
\setlength{\tabcolsep}{5pt}
\renewcommand{\arraystretch}{1.15}
\begin{adjustbox}{max width=\linewidth}
\begin{tabular}{ccccccccc}
\toprule
$\Delta t$ (ms) & ${N}_{t}$ & ${N}_{\exp }$ (WBT-SOE) & ${N}_{\exp }$ (Prony-SOE) & WBT-SOE kernel error & Computational time (s) & Time per step (ms) & Relative wavefield difference & Relative record difference \\
\midrule
2 & 5000 & 9 & 25 & $4.57\times {10}^{-5}$ & 25.23 & 5.05 & $3.86\times {10}^{-2}$ & $7.92\times {10}^{-2}$ \\
1 & 10000 & 9 & 26 & $8.33\times {10}^{-5}$ & 45.51 & 4.55 & $9.75\times {10}^{-3}$ & $1.98\times {10}^{-2}$ \\
0.5 & 20000 & 10 & 27 & $5.66\times {10}^{-5}$ & 98.07 & 4.90 & $2.63\times {10}^{-3}$ & $5.26\times {10}^{-3}$ \\
0.25 & 40000 & 11 & 29 & $4.00\times {10}^{-5}$ & 204.98 & 5.12 & $1.02\times {10}^{-3}$ & $2.30\times {10}^{-3}$ \\
0.125 & 80000 & 11 & 30 & $6.64\times {10}^{-5}$ & 415.87 & 5.20 & --- & --- \\
\bottomrule
\end{tabular}
\end{adjustbox}
\end{table*}

Table~\ref{tabIV} shows the computational results under different kernel-function tolerances for $T=10$~s and $\Delta t=1$~ms, with the errors taking the result of WBT-SOE at $\varepsilon ={10}^{-8}$ as the reference solution. In the 10~s long-duration simulation, each time the tolerance is tightened by one order of magnitude, WBT-SOE needs only 2--3 additional terms, whereas Prony-SOE needs 5--6 additional terms. ${E}_{2}$ decreases monotonically as the tolerance is tightened; for WBT-SOE it decreases from $3.39\times {10}^{-3}$ at $\varepsilon ={10}^{-3}$ to $6.83\times {10}^{-6}$ at $\varepsilon ={10}^{-6}$. The accuracies of the two methods at the same tolerance are similar; for example, at $\varepsilon ={10}^{-4}$ their ${E}_{2}$ values are $5.31\times {10}^{-4}$ and $3.75\times {10}^{-4}$, respectively, but the computational costs differ markedly: WBT-SOE uses only 9 terms and takes 37.99~s, whereas Prony-SOE requires 26 terms and takes 155.54~s. When $\varepsilon$ is tightened to ${ 10}^{-6}$, the 14 terms of WBT-SOE are still fewer than the 21 terms required by Prony-SOE ($\varepsilon ={10}^{-3}$), and the computational time is also reduced from 132.31~s to 70.80~s. The term-count advantage of WBT-SOE still holds in long-duration simulations, and the stricter the tolerance, the more memory variables and computational time are saved.

\begin{table*}[!t]
\centering
\caption{Effect of the kernel-function tolerance in the $T=10$~s simulation of the homogeneous medium ($Q=10$) ($\Delta t=1$~ms)}
\label{tabIV}
\small
\setlength{\tabcolsep}{5pt}
\renewcommand{\arraystretch}{1.15}
\begin{adjustbox}{max width=\linewidth}
\begin{tabular}{ccccccc}
\toprule
Method & $\varepsilon$ & ${N}_{\exp }$ & Kernel error & Computational time (s) & ${E}_{2}$ & Record error \\
\midrule
Prony-SOE & ${10}^{-3}$ & 21 & 9.32$\times{10}^{-4}$ & 132.31 & 3.57$\times{10}^{-3}$ & 8.87$\times{10}^{-3}$ \\
Prony-SOE & ${10}^{-4}$ & 26 & 9.78$\times{10}^{-5}$ & 155.54 & 3.75$\times{10}^{-4}$ & 9.32$\times{10}^{-4}$ \\
Prony-SOE & ${10}^{-5}$ & 31 & 9.65$\times{10}^{-6}$ & 220.77 & 3.70$\times{10}^{-5}$ & 9.20$\times{10}^{-5}$ \\
Prony-SOE & ${10}^{-6}$ & 37 & 9.72$\times{10}^{-7}$ & 264.41 & 3.72$\times{10}^{-6}$ & 9.26$\times{10}^{-6}$ \\
WBT-SOE & ${10}^{-3}$ & 7 & 5.76$\times{10}^{-4}$ & 27.28 & 3.39$\times{10}^{-3}$ & 8.42$\times{10}^{-3}$ \\
WBT-SOE & ${10}^{-4}$ & 9 & 8.33$\times{10}^{-5}$ & 37.99 & 5.31$\times{10}^{-4}$ & 1.31$\times{10}^{-3}$ \\
WBT-SOE & ${10}^{-5}$ & 12 & 4.45$\times{10}^{-6}$ & 59.16 & 3.26$\times{10}^{-5}$ & 8.06$\times{10}^{-5}$ \\
WBT-SOE & ${10}^{-6}$ & 14 & 7.42$\times{10}^{-7}$ & 70.80 & 6.83$\times{10}^{-6}$ & 1.67$\times{10}^{-5}$ \\
Reference & ${10}^{-8}$ & 21 & --- & 137.37 & --- & --- \\
\bottomrule
\end{tabular}
\end{adjustbox}
\end{table*}

\subsection{Two-Layer $Q$ Medium Model}\label{secIIIB}

\begin{figure*}[!t]
\centering
\includegraphics[width=0.95\textwidth]{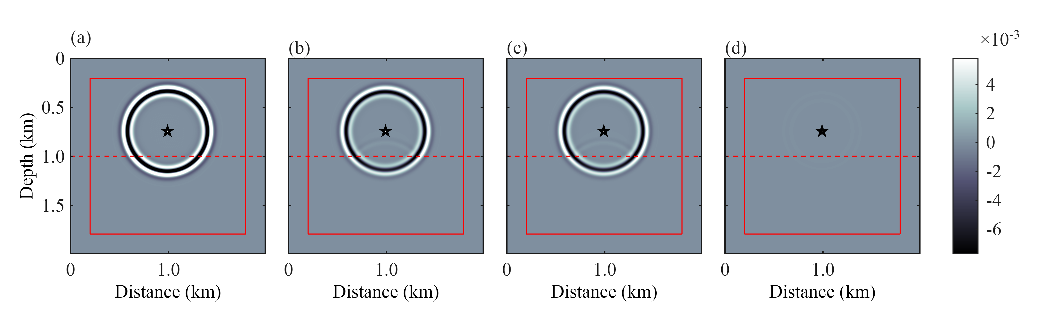}\\[1mm]
\includegraphics[width=0.95\textwidth]{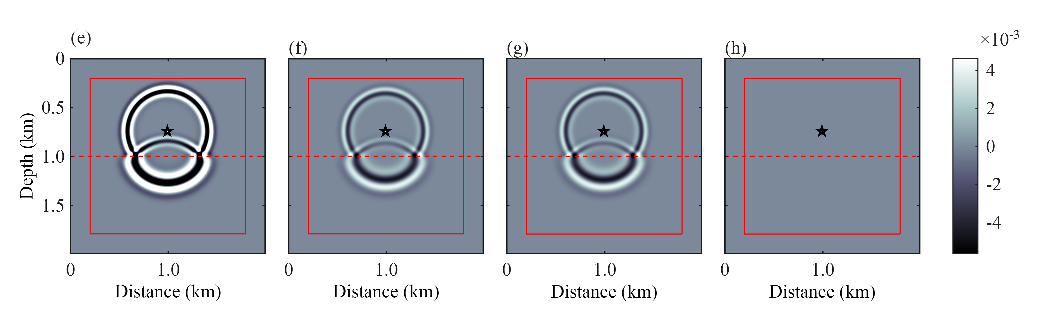}
\caption{Stress snapshots of the two-layer $Q$ media at $t=0.3$~s. The upper row (a)--(d) is Model 1 (same ${c}_{P}$, $Q=32/10$), and the lower row (e)--(h) is Model 2 (${c}_{P}=1800/3200$~m/s, $Q=10/32$). From left to right are the elastic medium, the reference solution, WBT-SOE ($\varepsilon {=10}^{-4}$), and the difference between WBT-SOE and the reference solution. The red dashed line denotes the interface, the thin red solid line denotes the inner boundary of the absorbing layer, and the pentagram denotes the source.}
\label{fig4}
\end{figure*}

To further verify the effectiveness of the algorithm in heterogeneous media, we carry out numerical experiments on two-layer models. The grid, source, and receiver ${R}_{1}$ are the same as in Section~\ref{secIIIA}; the horizontal interface is located at $z=1.0$~km, a receiver ${R}_{2}$ is placed below the interface at (1.0, 1.5)~km, and the simulation duration is $T=0.5$~s. In Model 1, the P-wave velocities of the upper and lower layers are both ${c}_{P}=1800$~m/s, and the quality factors are $Q=32$ and $Q=10$, respectively, so the two layers differ only in attenuation properties; in Model 2, the upper layer has ${c}_{P}=1800$~m/s and $Q=10$, and the lower layer has ${c}_{P}=3200$~m/s and $Q=32$, so the velocity and quality factor change abruptly at the same time. Fig.~\ref{fig4} shows the wavefield snapshots at $t=0.3$~s. In Model 1, if viscoacoustic attenuation and dispersion are not considered and only the velocity difference is considered, no interface reflection is produced; when viscoacoustic attenuation and dispersion are considered, the transmitted wave in the lower low-$Q$ zone has reduced amplitude and a delayed wavefront, and a weak reflection caused by the $Q$ contrast also appears in the upper layer. The complex modulus of the constant-$Q$ model depends on both the velocity and $Q$, so even if the velocity is continuous, an abrupt change in $Q$ still causes an impedance mismatch; the same phenomenon also appears in the three-dimensional two-layer model of \cite{ref33}. In Model 2, both the wave velocity and the quality factor differ on the two sides of the interface, and the wavefield response is affected by both interface reflection and medium attenuation. The velocity contrast produces a strong reflection at the interface, the lower quality factor of the upper layer subjects the transmitted wave to stronger amplitude attenuation, and the wavefront in the lower high-velocity region propagates farther. Compared with Model 1, this model further examines the applicability of the algorithm when the wave velocity and attenuation properties change simultaneously. Figs.~\ref{fig4}(d) and \ref{fig4}(h) show the differences between the WBT-SOE results and the reference solutions, respectively. For direct comparison, the difference plots use the same color scale as the corresponding wavefields, and the errors are not additionally amplified. The differences are almost invisible in the figures, and no obvious additional oscillation is observed near the interface. This indicates that, for the layered media involved in this example, WBT-SOE can properly handle the connection, at the boundaries between regions, of the exponential terms and coefficients corresponding to different fractional orders, and no identifiable numerical artifacts appear at the interface.

\begin{figure*}[!t]
\centering
\includegraphics[width=0.98\textwidth]{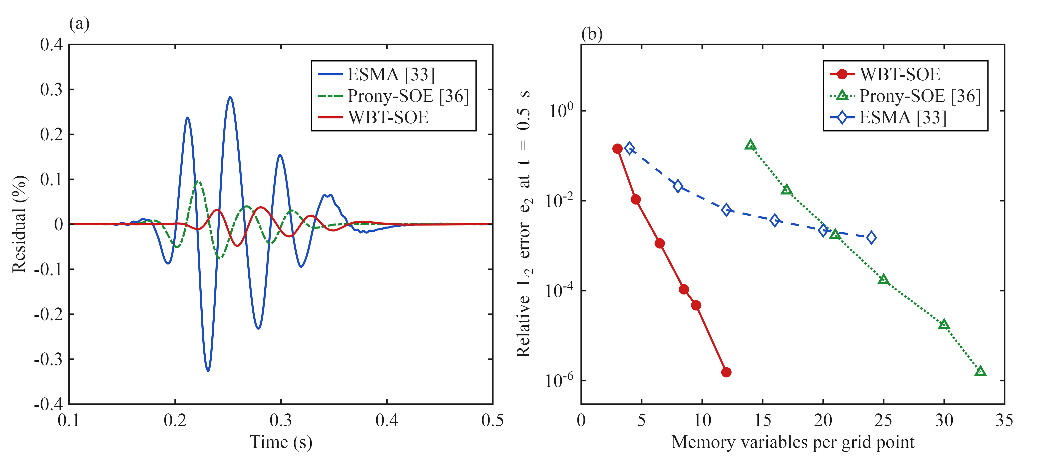}
\caption{Residuals and convergence of two-layer $Q$ medium Model 2. (a) Residuals of each method at ${R}_{1}$ ($\varepsilon ={10}^{-4}$, ESMA with 8 nodes), expressed as a percentage of the maximum absolute amplitude of the reference record. (b) Variation of the relative ${L}_{2}$ wavefield error ${E}_{2}$ at $t=0.5$~s with the average number of memory variables per grid point; from left to right, ESMA corresponds to 4--24 nodes.}
\label{fig5}
\end{figure*}

Fig.~\ref{fig5}(a) compares the residuals of each method at ${R}_{1}$ in Model 2; the results show that ESMA has the largest residual, followed by Prony-SOE, and WBT-SOE has the smallest. Fig.~\ref{fig5}(b) shows the variation of the residual with the number of memory variables, and its convergence trend is consistent with that of the homogeneous medium example. As the number of memory variables increases, the computational errors of all methods gradually decrease, but the numbers of memory variables required to reach the same accuracy differ markedly, and WBT-SOE can reach a given accuracy with fewer memory variables. Even when ESMA uses 24 nodes (${E}_{2}=1.52\times {10}^{-3}$), its accuracy is still lower than that of WBT-SOE; the latter uses 6-term and 7-term exponential approximations in the upper and lower layers, respectively (${E}_{2}=1.13\times {10}^{-3}$), and obtains higher computational accuracy.

Table~\ref{tabV} further compares the computational errors and costs of the methods. Under $\varepsilon ={10}^{-4}$, the errors of WBT-SOE and Prony-SOE are at similar levels (${E}_{2}$ is $1.13\times {10}^{-3}$ and $1.72\times {10}^{-3}$, respectively), but the computational time of WBT-SOE is reduced from 7.42~s to 1.46~s, a reduction of 80.3\%. This indicates that WBT-SOE can effectively reduce the storage requirement of memory variables and the computational cost while maintaining the wavefield accuracy. For layered media with abrupt partitioned changes in the quality factor, the method can both accurately describe the interface reflection and transmitted-wave attenuation caused by the quality-factor contrast and exhibit high computational efficiency.

\begin{table*}[!t]
\centering
\caption{Memory, time-stepping time, and wavefield error at $t=0.5$~s for two-layer $Q$ medium Model 2}
\label{tabV}
\small
\setlength{\tabcolsep}{5pt}
\renewcommand{\arraystretch}{1.15}
\begin{adjustbox}{max width=\linewidth}
\begin{tabular}{cccccc}
\toprule
Method & $\varepsilon$ & ${N}_{\exp }$ (upper/lower) & Computational time (s) & ${E}_{2}$ & ${E}_{\infty }$ \\
\midrule
ESMA & --- & 8/8 & 2.80 & $0.0211$ & $0.0193$ \\
ESMA & --- & 16/16 & 6.50 & $3.68\times { 10}^{-3}$ & $4.09\times { 10}^{-3}$ \\
ESMA & --- & 24/24 & 10.18 & $1.52\times { 10}^{-3}$ & $1.81\times { 10}^{-3}$ \\
Prony-SOE & ${10}^{-3}$ & 17/17 & 5.63 & $0.0167$ & $0.0248$ \\
Prony-SOE & ${10}^{-4}$ & 21/21 & 7.42 & $1.72\times { 10}^{-3}$ & $2.48\times { 10}^{-3}$ \\
Prony-SOE & ${10}^{-6}$ & 30/30 & 10.02 & $1.70\times { 10}^{-5}$ & $2.46\times { 10}^{-5}$ \\
WBT-SOE & ${10}^{-3}$ & 4/5 & 1.04 & $0.0107$ & $0.0255$ \\
WBT-SOE & ${10}^{-4}$ & 6/7 & 1.46 & $1.13\times { 10}^{-3}$ & $2.20\times { 10}^{-3}$ \\
WBT-SOE & ${10}^{-6}$ & 9/10 & 2.43 & $4.74\times { 10}^{-5}$ & $7.42\times { 10}^{-5}$ \\
\bottomrule
\end{tabular}
\end{adjustbox}
\end{table*}

\subsection{2D Gas Chimney Model}\label{secIIIC}

\begin{figure*}[!t]
\centering
\includegraphics[width=\textwidth]{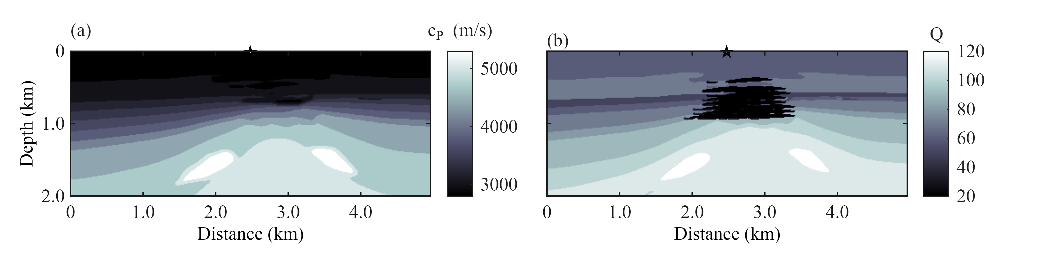}
\caption{2D gas chimney model. (a) P-wave velocity ${c}_{P}$; (b) quality factor $Q$. No absorbing layer is applied at the top of the model, and the star denotes the source.}
\label{fig6}
\end{figure*}

To further examine the computational accuracy and efficiency of WBT-SOE in complex heterogeneous media, numerical experiments are conducted on the 2D gas chimney model in \cite{ref45}, whose parameters and spatial distributions are shown in Fig.~\ref{fig6}. Compared with the previous two examples, this model has more complex velocity and quality factor distributions: the background P-wave velocity increases with depth, gradually rising from 2800~m/s in the shallow part to 5300~m/s in the deep part, and the background quality factor also varies with depth. A gas chimney is placed in the shallow central part of the model, within which the quality factor takes the values $Q=20$ and $Q=30$,forming a distinct local zone of strong attenuation. The entire model contains 10 different quality factor values and can be used to test the capability of the algorithm to handle multi-region attenuation parameters and complex wavefield propagation. The source is located at the center of the surface, 199 receivers are deployed along the surface at an interval of 25~m, and a free-surface condition is applied at the top boundary of the model.

\begin{figure*}[!t]
\centering
\includegraphics[width=0.95\textwidth]{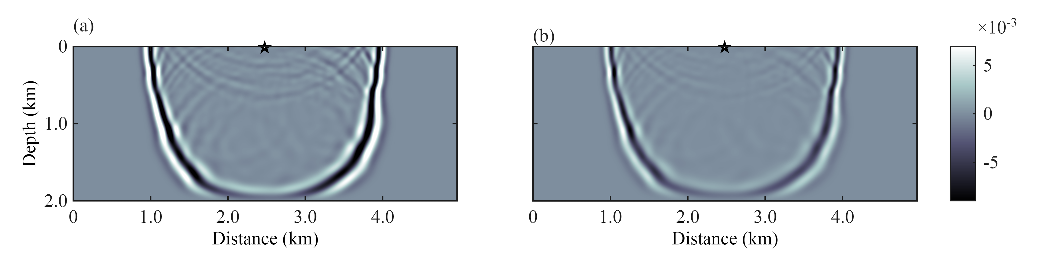}\\[1mm]
\includegraphics[width=0.95\textwidth]{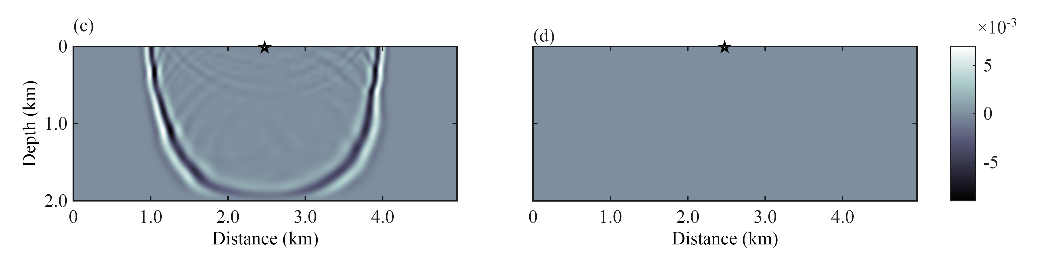}
\caption{Stress snapshots of the gas chimney model at $t=0.6$~s. (a) Elastic medium; (b) reference solution; (c) WBT-SOE ($\varepsilon {=10}^{-4}$); (d) difference between WBT-SOE and the reference solution. The star denotes the source.}
\label{fig7}
\end{figure*}

Fig.~\ref{fig7} shows the elastic wavefield, the viscoacoustic reference solution, the WBT-SOE result, and the difference between the latter two at $t=0.6$~s. Compared with the wavefield in the elastic medium, the amplitudes of the downgoing waves and interlayer reflected waves in the viscoacoustic medium are markedly reduced. When the seismic waves pass through the gas chimney, the wavefield experiences stronger attenuation owing to the low quality factor in this region, and the wavefield characteristics beneath the gas chimney change accordingly. The WBT-SOE result is basically consistent with the reference solution in wavefront shape and amplitude distribution, and no obvious error is visible in the difference plot, indicating that the method can accurately simulate the wavefield response under the combined effect of complex velocity structures and spatially varying attenuation.

\begin{figure*}[!t]
\centering
\includegraphics[width=0.94\textwidth]{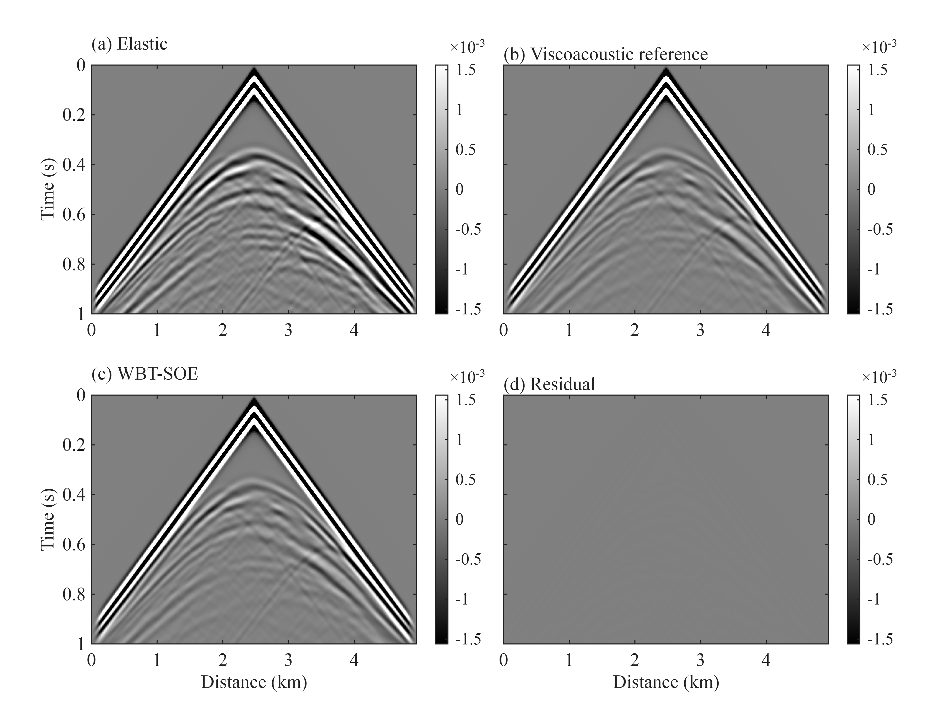}\\[1mm]
\includegraphics[width=0.43\textwidth]{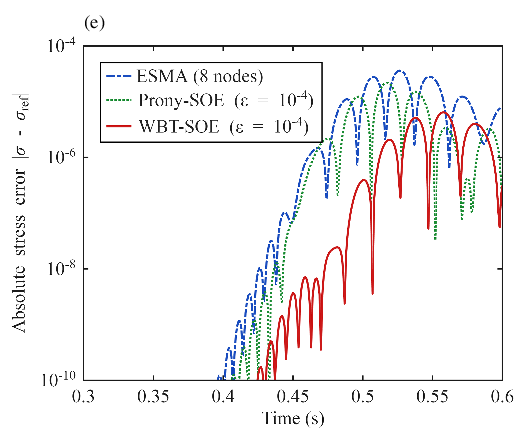}
\caption{Surface records of the gas chimney model. (a) Lossless acoustic gather. (b) Viscoacoustic reference gather. (c) WBT-SOE gather ($\varepsilon=10^{-4}$). (d) WBT-SOE gather minus the reference gather. (e) Single-trace absolute errors $|\sigma-\sigma_{\mathrm{ref}}|$ relative to the reference solution at $x=3.75$~km (logarithmic scale).}
\label{fig8}
\end{figure*}

To further compare the computational accuracy of different methods on actual observables, Fig.~\ref{fig8} shows the surface records and the errors of the single-trace record at $x=3.75$~km. In Fig.~\ref{fig8}(b), the energy of the events passing through the gas chimney region is markedly weaker than that of the records on both sides, reflecting the strong absorption in the gas-bearing zone. The surface record of WBT-SOE in Fig.~\ref{fig8}(c) is visually almost indistinguishable from the reference solution, indicating that it can well preserve the waveform and amplitude characteristics in complex media. Fig.~\ref{fig8}(d) shows the difference between the WBT-SOE and reference gathers. Fig.~\ref{fig8}(e) further compares the single-trace absolute errors of the methods under the same tolerance $\varepsilon ={10}^{-4}$; the maximum absolute errors of WBT-SOE, Prony-SOE, and ESMA (8 nodes) are $6.45\times {10}^{-6}$, $2.17\times {10}^{-5}$, and $3.62\times {10}^{-5}$, respectively. Compared with WBT-SOE, Prony-SOE uses about three times as many exponential terms, yet its maximum absolute error is still about three times that of the former. This indicates that, for media with complex spatial distributions of the quality factor, adopting only a uniform kernel function tolerance cannot guarantee the same wavefield computational accuracy.

Table~\ref{tabVI} summarizes the memory cost, computational time, and errors of the methods for this model. Owing to the differences among regions with different quality factors, WBT-SOE adaptively allocates exponential terms according to the accuracy requirement of each region. At $\varepsilon ={10}^{-4}$, a 5-term exponential approximation is used in the high-quality-factor background region and 7 terms are used in the low-quality-factor gas chimney region, far fewer than the 22-term exponential approximation required by Prony-SOE. Meanwhile, in terms of the wavefield error metric ${ E}_{2}$, the error of WBT-SOE is $7.25\times 1{0}^{-4}$, which is also significantly lower than the $2.98\times 1{0}^{-3}$ of Prony-SOE.

Under similar accuracy requirements, the computational time with WBT-SOE decreases from 17.02~s to 2.97~s, a reduction of 82.5\%. ESMA requires an increase to 24 nodes to achieve an error level close to that of WBT-SOE, with a computational time of 20.17~s, about 6.8 times that of WBT-SOE. These results indicate that, in complex media with many quality factor values and nonuniform spatial distributions, WBT-SOE can significantly reduce the number of memory variables and the computational cost while maintaining wavefield computational accuracy through region-adaptive allocation of exponential terms. Compared with the previous two examples, this model further verifies the applicability of the method in complex heterogeneous media and its advantage in computational efficiency.

\begin{table*}[!t]
\centering
\caption{Memory cost, computational time, and errors for the gas chimney model}
\label{tabVI}
\small
\setlength{\tabcolsep}{5pt}
\renewcommand{\arraystretch}{1.15}
\begin{adjustbox}{max width=\linewidth}
\begin{tabular}{ccccccc}
\toprule
Method & $\varepsilon$ & ${N}_{\exp }$ & ${\bar{N}}_{\exp }$ & Computational time (s) & ${E}_{2}$ & ${E}_{rec}$ \\
\midrule
ESMA & --- & 8 & 8.00 & 5.10 & $6.54\times { 10}^{-3}$ & $1.51\times { 10}^{-3}$ \\
ESMA & --- & 16 & 16.00 & 13.93 & $1.07\times { 10}^{-3}$ & $2.59\times { 10}^{-4}$ \\
ESMA & --- & 24 & 24.00 & 20.17 & $4.33\times { 10}^{-4}$ & $1.07\times { 10}^{-4}$ \\
Prony-SOE & ${10}^{-3}$ & 17 & 17.00 & 14.01 & $0.0296$ & $7.93\times { 10}^{-3}$ \\
Prony-SOE & ${10}^{-4}$ & 22 & 22.00 & 17.02 & $2.98\times { 10}^{-3}$ & $7.96\times { 10}^{-4}$ \\
Prony-SOE & ${10}^{-5}$ & 25 & 25.00 & 18.96 & $2.98\times { 10}^{-4}$ & $7.97\times { 10}^{-5}$ \\
Prony-SOE & ${10}^{-6}$ & 29--30 & 29.50 & 22.28 & $2.96\times { 10}^{-5}$ & $7.92\times { 10}^{-6}$ \\
WBT-SOE & ${10}^{-3}$ & 3--5 & 3.76 & 1.93 & $9.85\times { 10}^{-3}$ & $3.12\times { 10}^{-3}$ \\
WBT-SOE & ${10}^{-4}$ & 5--7 & 5.51 & 2.97 & $7.25\times { 10}^{-4}$ & $2.44\times { 10}^{-4}$ \\
WBT-SOE & ${10}^{-5}$ & 7--8 & 7.08 & 3.70 & $2.06\times { 10}^{-4}$ & $6.81\times { 10}^{-5}$ \\
WBT-SOE & ${10}^{-6}$ & 9--10 & 9.05 & 5.66 & $1.99\times { 10}^{-5}$ & $6.24\times { 10}^{-6}$ \\
\bottomrule
\end{tabular}
\end{adjustbox}
\end{table*}

\subsection{2D Overthrust Model}\label{secIIID}

\begin{figure*}[!t]
\centering
\includegraphics[width=0.49\textwidth]{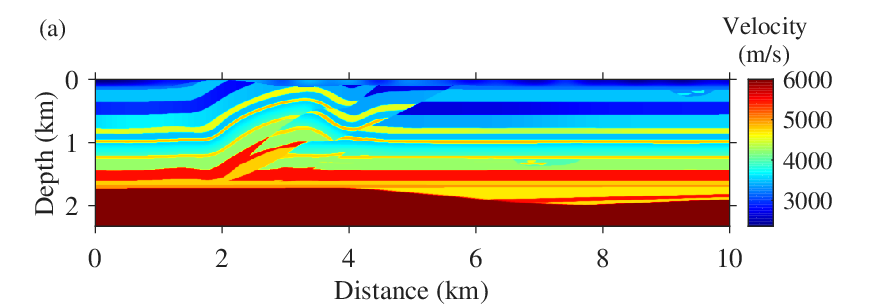}\hfill
\includegraphics[width=0.49\textwidth]{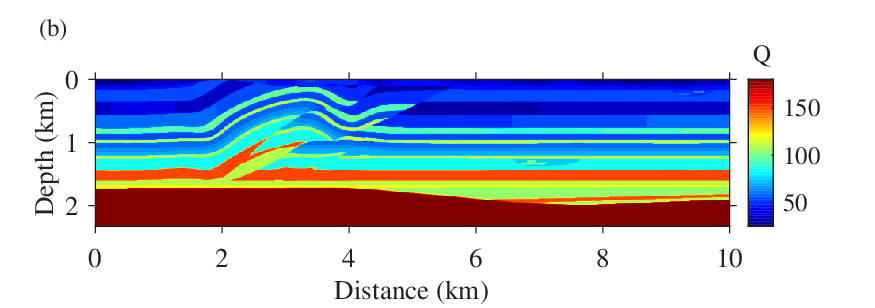}
\caption{2D overthrust model. (a) P-wave velocity; (b) quality factor estimated by Eq.~\eqref{eq44} and reduced to one quarter.}
\label{fig9}
\end{figure*}

To further test the computational accuracy and efficiency of WBT-SOE in structurally complex media, 2D viscoacoustic wavefield simulation is performed using the Overthrust model released by SEG/EAGE. The model contains thrust faults, folds, and pronounced lateral velocity variations, with complex geological interfaces and a nonuniform velocity distribution, and can be used to examine the capability of numerical methods to simulate wave propagation and energy attenuation under complex structural conditions. The P-wave velocity data are taken from the SEG/EAGE Salt and Overthrust Models dataset released on SEG Wiki \cite{ref46}. In this paper, one 2D section is selected as the computational model, as shown in Fig.~\ref{fig9}(a), with P-wave velocities in the range of 2357--6000~m/s. The quality factor is estimated using the empirical P-wave velocity--quality factor relation proposed by Li \cite{ref47}:

\begin{equation}\label{eq44}
Q=14{V}_{P}^{2.2},
\end{equation}
\noindent where ${V}_{P}$ is in km/s. This relation yields low $Q$ in low-velocity zones and high $Q$ in high-velocity zones, consistent with the general rule that attenuation in sedimentary rocks increases as velocity decreases. To highlight the attenuation effect and facilitate the identification of wavefield differences at different propagation stages, the quality factor is uniformly reduced to one quarter of its original value, i.e., $Q=3.5{V}_{P}^{2.2}$, so that the overall $Q$ values lie between 25 and 180, with a total of 32 distinct values (Fig.~\ref{fig9}(b)). The model grid is $187\times 801$, with $\Delta x=\Delta z=12.5$~m; the source is located at ($x$, $z$) = (5.0, 0.0125)~km, 401 receivers are deployed on the surface at an interval of 25~m, the top boundary is a free surface, and the simulation duration is $T=2.0$~s (2000 time steps).

\begin{figure*}[!t]
\centering
\includegraphics[width=\linewidth]{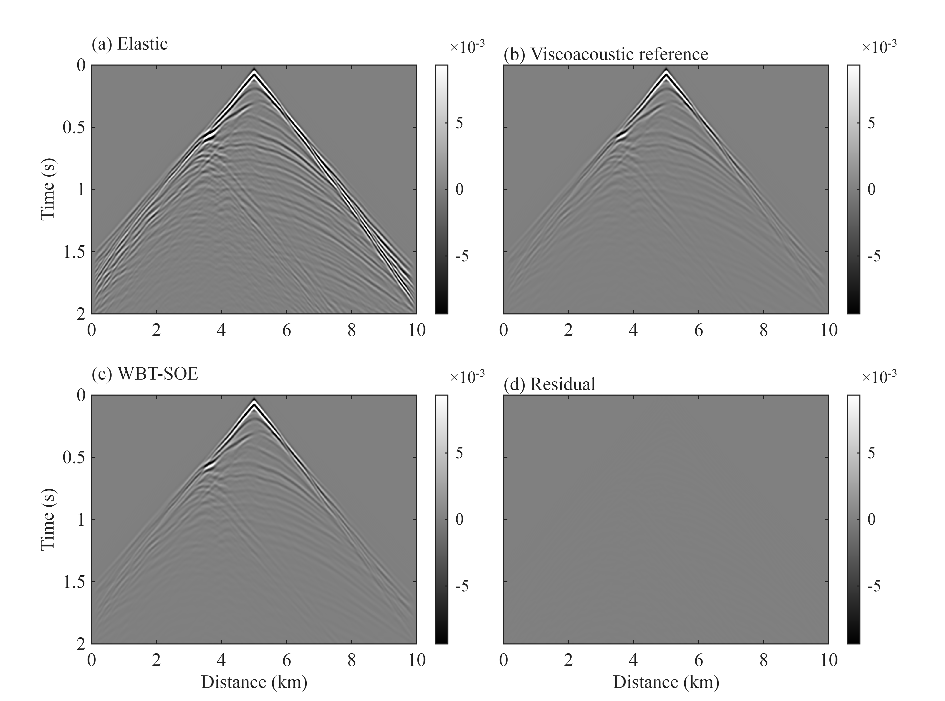}
\caption{Surface shot gathers of the 2D overthrust model. (a) Lossless acoustic gather. (b) Viscoacoustic reference gather. (c) WBT-SOE gather ($\varepsilon=10^{-4}$). (d) WBT-SOE gather minus the reference gather.}
\label{fig10}
\end{figure*}

Fig.~\ref{fig10}(a) shows the acoustic gather without attenuation, and Fig.~\ref{fig10}(b) shows the viscoacoustic reference gather. Figs.~\ref{fig10}(c) and \ref{fig10}(d) show the WBT-SOE gather and the WBT-SOE gather minus the reference gather, respectively. In the acoustic record, the direct wave excited by the source and the reflected waves generated by the thrust faults and folds are all clearly visible, and the bending and offsetting of events caused by the complex structures are particularly evident near $x\approx3.5$~km, $t\approx0.6$~s. By contrast, the wavefield amplitude in the viscoacoustic record is reduced overall; as the propagation time increases, the energy attenuation of later arrivals becomes more pronounced, and the amplitudes of deep reflections are also significantly reduced. These differences reflect the energy dissipation and dispersion effects in viscoacoustic media. Since the quality factor in the model varies spatially, the degree of wavefield attenuation also differs along different propagation paths.

\begin{figure*}[!t]
\centering
\includegraphics[width=0.98\textwidth]{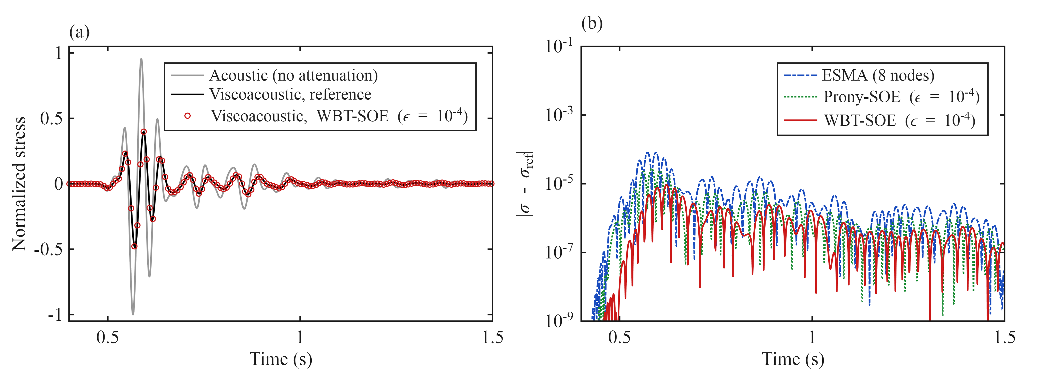}\\[1mm]
\includegraphics[width=0.98\textwidth]{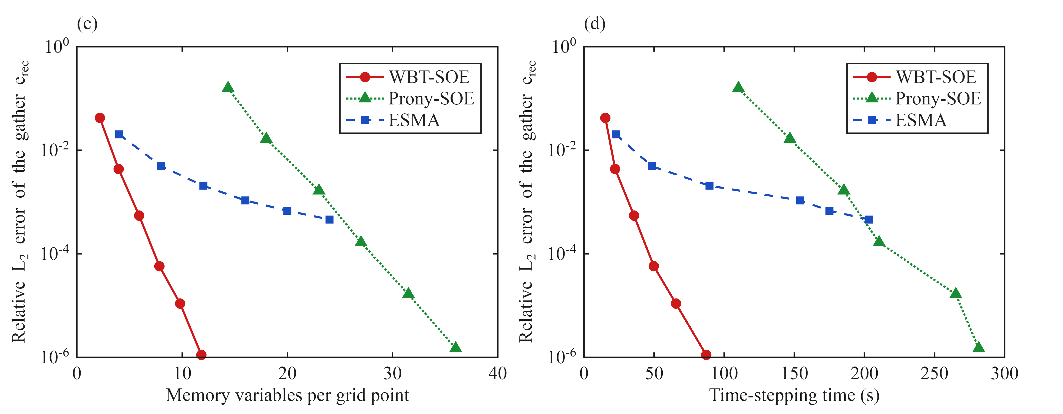}
\caption{Accuracy and efficiency for the 2D overthrust model. (a) Stress records at $x=3.5$~km, where the gray line denotes the acoustic record, the black line denotes the viscoacoustic reference solution, and the circles denote WBT-SOE ($\varepsilon ={10}^{-4}$), all normalized by the maximum amplitude of the acoustic record; (b) absolute errors of the methods at this trace; (c) relative gather error ${e}_{\mathrm{rec}}$ versus the number of memory variables per grid point; (d) ${e}_{\mathrm{rec}}$ versus time-stepping time. From left to right, WBT-SOE and Prony-SOE correspond to $\varepsilon ={10}^{-3},\ldots ,{10}^{-6}$, and ESMA corresponds to 8, 16, and 24 nodes.}
\label{fig11}
\end{figure*}

Fig.~\ref{fig11}(b) compares the absolute errors of different methods on the single-trace record at $x=3.5$~km. Under the same tolerance $\varepsilon =1{0}^{-4}$, the maximum absolute errors of WBT-SOE, Prony-SOE, and ESMA with 8 nodes are $9.31\times 1{0}^{-6},2.77\times 1{0}^{-5}$, and $8.10\times 1{0}^{-5}$, respectively. WBT-SOE maintains low errors throughout the entire recording period, indicating that it achieves good simulation accuracy for the amplitudes and phases of different arrivals in structurally complex media. Figs.~\ref{fig11}(c) and \ref{fig11}(d) show the variation of the relative gather error ${E}_{rec}$ with the number of memory variables per grid point and with the time-stepping computational time, respectively, and the detailed results are listed in Table~\ref{tabVII}. At $\varepsilon =1{0}^{-4}$, WBT-SOE allocates 5--7 exponential terms according to the approximation requirements of different subdomains, requiring on average only 5.91 memory variables per grid point, whereas Prony-SOE requires 23 terms. Correspondingly, the computational time with WBT-SOE decreases from 210.57~s to 39.25~s, a reduction of 81.4\%. Meanwhile, the relative gather error decreases from $1.65\times 1{0}^{-3}$ to $5.46\times 1{0}^{-4}$, and the relative ${L}_{2}$ wavefield error ${E}_{2}$ also decreases from $6.84\times 1{0}^{-3}$ to $3.18\times 1{0}^{-3}$. This indicates that WBT-SOE reduces the number of memory variables without sacrificing wavefield computational accuracy. When the tolerance is further tightened to $\varepsilon =1{0}^{-6}$, WBT-SOE uses on average 9.80 exponential terms, with a relative gather error of $1.09\times 1{0}^{-5}$ and a computational time of 77.23~s. By contrast, Prony-SOE requires on average 31.51 exponential terms, with a relative gather error of $1.64\times 1{0}^{-5}$ and a computational time of 288.98~s. The computational time of WBT-SOE is only 26.7\% of that of Prony-SOE. Even when ESMA is increased to 24 nodes, its relative gather error is still $4.60\times 1{0}^{-4}$, and its computational time reaches 248.27~s, about 6.3 times that of WBT-SOE at $\varepsilon =1{0}^{-4}$.

The results for the 2D overthrust model show that WBT-SOE can accurately simulate the wavefield variations caused by complex geological interfaces and the attenuation effects in heterogeneous media, and significantly reduces the number of memory variables and the computational cost while maintaining high computational accuracy. As the number of quality factor values increases, the advantage of its region-adaptive exponential approximation becomes more evident. These results verify the applicability of WBT-SOE in complex heterogeneous media. 

\begin{table*}[!t]
\centering
\caption{Computational time and errors for the 2D overthrust model ($T=1.5$~s)}
\label{tabVII}
\small
\setlength{\tabcolsep}{5pt}
\renewcommand{\arraystretch}{1.15}
\begin{adjustbox}{max width=\linewidth}
\begin{tabular}{ccccccc}
\toprule
Method & $\varepsilon$ & ${N}_{\exp }$ & ${\overline{N}}_{\exp }$ & Computational time (s) & ${E}_{2}$ & ${E}_{rec}$ \\
\midrule
ESMA & --- & 8 & 8.00 & 55.41 & $0.0162$ & $4.93\times {10}^{-3}$ \\
ESMA & --- & 16 & 16.00 & 184.59 & $3.00\times {10}^{-3}$ & $1.07\times {10}^{-3}$ \\
ESMA & --- & 24 & 24.00 & 248.27 & $1.27\times {10}^{-3}$ & $4.60\times {10}^{-4}$ \\
Prony-SOE & ${10}^{-3}$ & 18 & 18.00 & 167.66 & $0.0681$ & $0.0164$ \\
Prony-SOE & ${10}^{-4}$ & 23 & 23.00 & 210.57 & $6.84\times {10}^{-3}$ & $1.65\times {10}^{-3}$ \\
Prony-SOE & ${10}^{-5}$ & 27 & 27.00 & 250.37 & $6.85\times {10}^{-4}$ & $1.65\times {10}^{-4}$ \\
Prony-SOE & ${10}^{-6}$ & 31--32 & 31.51 & 288.98 & $6.79\times {10}^{-5}$ & $1.64\times {10}^{-5}$ \\
WBT-SOE & ${10}^{-3}$ & 3--5 & 3.95 & 31.92 & $0.0201$ & $4.33\times {10}^{-3}$ \\
WBT-SOE & ${10}^{-4}$ & 5--7 & 5.91 & 39.25 & $3.18\times {10}^{-3}$ & $5.46\times {10}^{-4}$ \\
WBT-SOE & ${10}^{-5}$ & 7--9 & 7.83 & 57.11 & $3.29\times {10}^{-4}$ & $5.75\times {10}^{-5}$ \\
WBT-SOE & ${10}^{-6}$ & 9--11 & 9.80 & 77.23 & $4.55\times {10}^{-5}$ & $1.09\times {10}^{-5}$ \\
Reference & ${10}^{-8}$ & 40 & 40.00 & 363.23 & --- & --- \\
\bottomrule
\end{tabular}
\end{adjustbox}
\end{table*}

\section{Conclusions and Outlook}\label{secIV}

The fractional viscoacoustic wave equations can simultaneously characterize amplitude attenuation and velocity dispersion in seismic wave propagation, but the history convolution in their stress--strain relation requires storing the wavefields at all time levels, so the memory and computational cost grow rapidly with the simulation duration, which limits the practical application of the equations. To this end, this paper proposes the WBT-SOE algorithm, which approximates the fractional kernel function with a small number of exponential terms. The algorithm first uses weighted balanced truncation to reduce the order of a high-accuracy initial sum-of-exponentials, and then, taking the relative error of the kernel function as the objective, removes redundant exponential terms one by one through positivity-preserving nonlinear optimization, thereby compressing the memory variables to the greatest extent while satisfying the prescribed accuracy. The resulting decay rates and weights are always positive and can be directly substituted into the recursive scheme of the memory variables, transforming the history convolution into step-by-step updates of a small number of memory variables; combined with a domain decomposition strategy based on quality factor partitioning, the method can be directly applied to heterogeneous media with spatially varying $Q$ values.

The numerical experiments on multiple models show that the method accurately reproduces amplitude attenuation and velocity dispersion while completing the computation with significantly fewer memory variables than Prony-SOE and ESMA, markedly improving computational efficiency and achieving a good balance between accuracy and efficiency. The method exhibits strong model applicability: good simulation results are obtained for homogeneous media, layered media with abrupt $Q$ changes, and the strongly heterogeneous gas chimney model; even for the overthrust model containing 32 quality factor values, both computational efficiency and accuracy are achieved. In addition, the required number of exponential terms grows slowly with increasing simulation duration and decreasing time step, making the method also suitable for long-duration wavefield simulation. In summary, these properties indicate that the method has good application prospects in practical seismic wavefield simulation and imaging. The numerical experiments in this paper are limited to 2D viscoacoustic media; future work will extend the method to 3D viscoelastic and anisotropic media, improve computational efficiency with CUDA parallel techniques, and apply it to large-scale imaging and inversion problems such as $Q$-compensated reverse time migration and viscoacoustic full-waveform inversion.

\section*{Data and Code Availability}

The code supporting the conclusions of this paper is publicly available on GitHub at \url{https://github.com/geophysics-Opensource-code/-soe-wbt-fractional-viscoacoustic}.

\newpage
\begingroup\emergencystretch=3em
\definecolor{IEEEdoiBlue}{RGB}{0,57,138}
\hypersetup{urlcolor=IEEEdoiBlue}

\endgroup

\end{document}